%% file: TANCO_main.tex
\PassOptionsToPackage{noabbrev}{cleveref}
\documentclass[onefignum,onetabnum]{siamonline250211}

\input{TANCO_shared}
\usepackage[nocompress,space]{cite}

\begin{document}

\maketitle

\begin{abstract}
Reconstructing trajectories of stochastic partial differential equations (SPDEs) requires capturing how stochastic forcing shapes each realization. While existing neural operators primarily focus on solution approximation, relatively little attention has been devoted to identifying which stochastic information is relevant to the solution dynamics. Here, we propose a tangent-aware noise compression and operator learning (TANCO) framework for goal-oriented trajectory reconstruction under prescribed observation budgets. TANCO exploits the tangent dynamics of a learned evolution operator to identify informative noise directions and integrates the resulting observations with a structure-informed neural operator. Theoretically, we establish linearized observation optimality, perturbation bounds for learned observations, and end-to-end reconstruction error bounds, and characterize the optimal reconstruction risk in the Gaussian small-noise regime. Across six SPDE benchmark configurations, TANCO consistently achieves superior trajectory reconstruction accuracy compared with six neural operator baselines, despite receiving only a reduced representation of the stochastic forcing. Further experiments demonstrate its observation efficiency and cross-operator transferability and support the underlying theoretical analysis. More broadly, this work advances a perspective in scientific machine learning where learned operators serve not only to approximate complex dynamics but also to determine what information is most valuable for their reconstruction.
\end{abstract}



\section{Introduction}

\subsection{Background and Motivation}
Stochastic partial differential equations (SPDEs) provide a mathematical framework for describing the evolution of complex systems under random perturbations, with applications ranging from fluid dynamics and wave propagation to statistical physics and interface growth \cite{flandoli2008introduction,debussche1999numerical,parisi1980perturbation,kardar1986dynamic}. Unlike deterministic PDEs, the solution of an SPDE depends not only on the initial condition but also on the particular realization of the stochastic driving process \cite{hairer2011rough,hairer2014theory}. Accurately resolving this dependence is essential for pathwise simulation, uncertainty quantification, and the analysis of stochastic dynamics. However, conventional numerical methods often require fine spatiotemporal discretizations, making repeated solution evaluations computationally expensive \cite{jentzen2009overcoming,cornalba2025multilevel}. These challenges motivate the development of data-driven approaches that learn the underlying solution operators and enable efficient reconstruction of stochastic solution trajectories.

Neural operators offer a promising approach to accelerating the solution of SPDEs by learning mappings from initial conditions and stochastic forcing to solution trajectories \cite{salvi2022neural}. Existing approaches primarily focus on improving the approximation of these mappings, with the stochastic forcing typically supplied as a prescribed input. However, as the spatiotemporal resolution increases, the discretized stochastic input becomes increasingly high-dimensional, introducing an additional challenge beyond operator approximation itself \cite{zhang2014recursive,grigo2019bayesian,jentzen2011higher,lord2025piecewise,muller2007lower}. In many cases, accurately reconstructing a solution trajectory may not require access to the entire realization of the stochastic driving process. This raises a fundamental question that motivates the present work: given a limited observation budget, which information about the stochastic forcing should be retained to accurately reconstruct the corresponding solution trajectory?

Addressing this question requires distinguishing the statistical importance of stochastic inputs from their dynamical relevance. Noise directions with similar statistical significance may induce substantially different responses in the solution trajectory \cite{zahm2020gradient,chen2025coupled}. Consequently, minimizing the noise approximation error does not necessarily minimize the trajectory reconstruction error \cite{salem2019gaussian,attia2018goal}. This distinction motivates goal-oriented noise observation, in which stochastic information is selected according to its influence on the solution dynamics.

\subsection{Related Work}

\paragraph{\textbf{Operator learning for stochastic dynamics}}
Neural operators have emerged as a powerful paradigm for approximating solution operators of PDEs from data \cite{azizzadenesheli2024neural}. Representative approaches, such as DeepONet \cite{lu2021learning}, FNO \cite{li2021fourier}, and Galerkin Transformer \cite{cao2021choose}, employ different architectural mechanisms to learn mappings between function spaces. Complementary developments in operator regression have explored low-rank representations to improve the computational efficiency of learning operators from data \cite{turri2026randomized}. This paradigm has subsequently been extended to SPDEs by incorporating the mathematical structure of stochastic dynamics. In particular, Neural SPDEs \cite{salvi2022neural} exploit the mild solution formulation, while NORS \cite{hu2022neural} and DLR-Net \cite{gong2023deep} leverage regularity structures and latent regularity features to represent the interactions between stochastic forcing and nonlinear dynamics. Despite these advances, existing studies primarily emphasize the approximation of solution operators given prescribed stochastic inputs \cite{pmlr-v306-shi26i,bahmani2025neural}. The design of stochastic input representations specifically tailored to trajectory reconstruction under limited observation budgets remains comparatively less explored.

\paragraph{\textbf{Numerical approximation under limited stochastic information}}
In the framework of information-based complexity, the numerical approximation of stochastic differential equations has been studied under constraints on the available information about the driving process \cite{muller2006minimal,muller2002optimal}. Research in this direction has established lower bounds on approximation errors and developed asymptotically optimal algorithms based on adaptive sampling \cite{hofmann2000optimal}, nonuniform discretization \cite{muller2007lower}, and linear observations \cite{hofmann2002linear}. While these approaches typically exploit equation-specific analytical properties, our work explores a complementary direction in which informative noise observations are derived from learned evolution dynamics.

\paragraph{\textbf{Goal-oriented dimension reduction and observation design}}
The goal is to represent the inputs in fewer dimensions while preserving the information relevant to specified outputs \cite{chen2025coupled,spantini2017goal}. Active subspace methods \cite{constantine2014active,cui2020active} and gradient-based dimension reduction \cite{zahm2020gradient,yuan2025efficient} achieve this by exploiting the sensitivity of model outputs to input perturbations, while goal-oriented experimental design selects observations to reduce uncertainty in quantities of interest \cite{lee2019modified}. Building upon these ideas, our work extends the goal-oriented perspective to stochastic operator learning, where noise observations are constructed from the tangent dynamics of a learned evolution operator to minimize a linearized trajectory reconstruction error.

\begin{figure}[t]
    \centering
    \includegraphics[width=\textwidth]{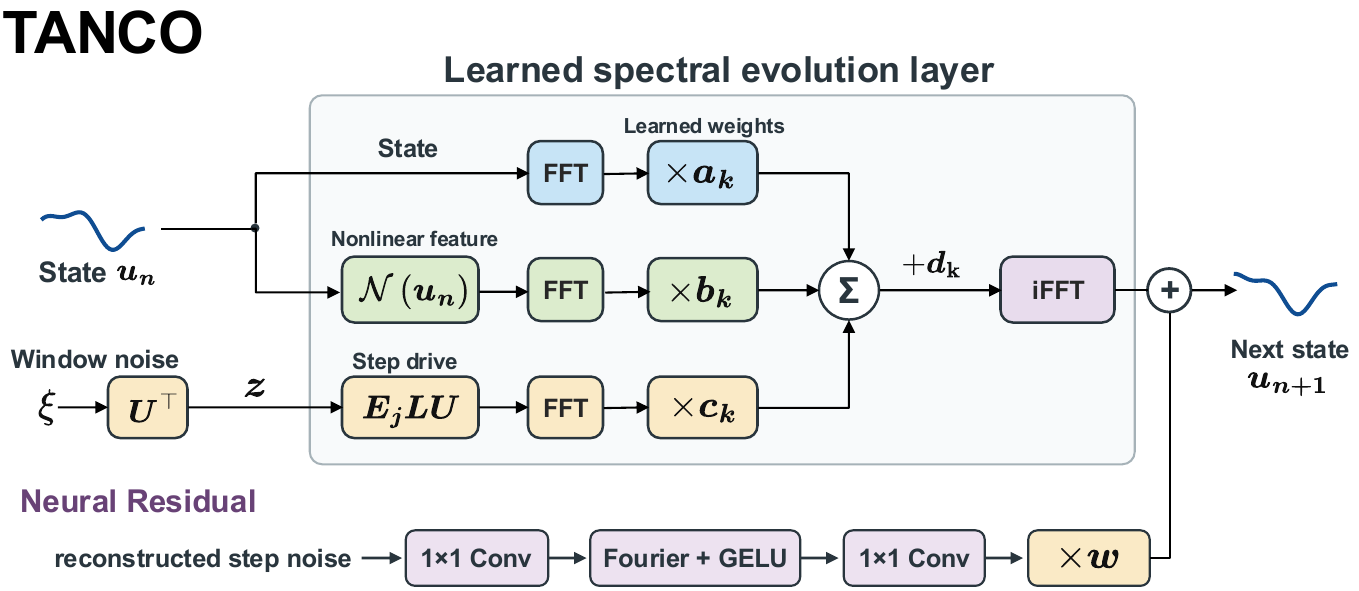}
    \vspace{-0.2in} 
    \caption{TANCO framework.}
    \vspace{-0.2in} 
    \label{fig:teaser}
\end{figure}

\subsection{Main Contributions}
Motivated by the above considerations, we propose \emph{\textbf{TANCO}}, a tangent-aware noise compression and operator learning framework for goal-oriented reconstruction of SPDEs under limited noise observations, whose framework is shown in \Cref{fig:teaser}. The central idea is to exploit learned evolution dynamics not only for solution approximation but also for identifying the stochastic information relevant to trajectory reconstruction. By integrating dynamics-informed noise observations with a structure-informed neural operator, TANCO connects stochastic information acquisition with solution operator learning. The main contributions are summarized as follows:
\begin{itemize}
    \item We develop a tangent-aware noise compression mechanism that identifies informative noise directions through the sensitivity of learned evolution dynamics. The resulting modewise Gram formulation, together with endpoint anchoring and sensitivity-based budget allocation, enables goal-oriented noise observation.
    \item We construct an observation-conditioned neural operator that explicitly separates linear propagation, nonlinear interactions, and stochastic forcing in the spectral domain. The architecture combines an efficiently calibrated spectral evolution layer with a lightweight neural residual branch to enhance its representation capacity.
    \item We establish the optimality of noise observations for the linearized reconstruction objective and derive perturbation bounds for observation subspaces constructed from learned dynamics. We further characterize the optimal reconstruction risk and its nonlinear curvature correction in the Gaussian small-noise regime, together with end-to-end reconstruction error bounds.
    \item Through four sets of numerical experiments across six SPDE benchmark configurations, we demonstrate the reconstruction accuracy, observation efficiency, and cross-operator transferability of TANCO. Furthermore, we provide numerical evidence that the learned dynamics accurately recover the noise sensitivity geometry of the reference dynamics and that the linearized compression risk closely characterizes its nonlinear counterpart.
\end{itemize}

\subsection{Organization}
This paper is organized as follows: \Cref{sec:Preliminaries} introduces the preliminaries and problem formulation; \Cref{sec:method} presents the TANCO framework, followed by theoretical analysis in \Cref{sec:theory}; \Cref{sec:experiment} reports the numerical experiments; and \Cref{sec:conclusion} concludes the main text. \Cref{app:discretization,app:model_parameter_counts,app:dataset,app:observation_budgets,app:ablation} provide additional experimental details and the ablation study.

\section{Preliminaries} \label{sec:Preliminaries}
In this section, we introduce the mathematical preliminaries of stochastic evolution equations and their associated solution operators, and formulate the operator learning problem under limited noise observations.

\paragraph{\textbf{Notation}}
Throughout this paper, $\|\cdot\|_2$ denotes the Euclidean norm of a vector and $|\cdot|$ the absolute value of a scalar. For a matrix $A$, $\|A\|_{\rm op}$ is the operator norm induced by the Euclidean norm and $\|A\|_F$ is the Frobenius norm; for an operator, the unsubscripted norm $\|\cdot\|$ denotes the corresponding operator norm. We write $\mathbb E[\cdot]$ for expectation. For a random variable $V$, $\|V\|_{L^2}=(\mathbb E[\|V\|_2^2])^{1/2}$, whereas in the numerical experiments $\|\cdot\|_{L^2}$ applied to a trajectory denotes the discrete norm over all spatial and temporal grid points. The weighted trajectory norm is $\|v\|_W=\|Wv\|_2$, where $W$ stacks the weighted selectors $\sqrt{\omega_j}S_j$ of \Cref{eq:sensitivity_Gram_matrix} block diagonally; this is the norm in which the trajectory error is measured in \Cref{sec:theory} and in the risk comparison of \Cref{sec:experiment}.

\subsection{Stochastic Evolution Equations and Solution Operators}
Let $\mathcal H$ and $\mathcal U$ be separable Hilbert spaces representing the state space and the noise space, respectively. We consider a class of stochastic evolution equations of the form
\begin{equation} \label{eq:spde_def}
\begin{aligned}
\mathrm du(t) &=\mathcal A(u(t))\,\mathrm dt +\mathcal B(u(t))\,\mathrm dZ(t), \quad t\in(0,T],\\
u(0)&=u_0,
\end{aligned}
\end{equation}
where $\mathcal A$ is a nonlinear drift operator, $\mathcal B$ characterizes the coupling between the state and the stochastic forcing, and $Z$ is a prescribed stochastic driving process on $\mathcal U$. Assuming pathwise well-posedness, each realization of the driving process $Z$, together with the initial condition $u_0$, uniquely determines a solution trajectory.

For the periodic domains, we use a Fourier spectral discretization in space, with Fourier transforms computed by the fast Fourier transform (FFT). After spatial and temporal discretization of \Cref{eq:spde_def} (see \Cref{app:discretization} for the benchmark configurations), we obtain a finite-dimensional stochastic dynamical system of the form
\begin{equation} \label{eq:discrete_dynamics} u_{j+1}=F_j(u_j,\xi_j),\quad j=0,\ldots,M-1, 
\end{equation}
where $u_j\in\mathbb R^{n\times 1}$ is the discrete state at time $t_j$ and $\xi_j\in\mathbb R^{d\times 1}$ is the stochastic input over $[t_j,t_{j+1}]$. Both are column vectors. The discretization induces the known numerical evolution map
\[
F_j:\mathbb R^{n\times 1}\times\mathbb R^{d\times 1}
\longrightarrow\mathbb R^{n\times 1},\qquad
(u_j,\xi_j)\longmapsto u_{j+1}.
\]

We consider the discrete dynamics~\eqref{eq:discrete_dynamics} over a temporal window of $m$ time steps. Relabeling the time indices locally within each window, we collect the stochastic inputs and the corresponding solution states into the vectors
\begin{equation}
\begin{aligned}
\boldsymbol{\xi} &=(\xi_0;\ldots;\xi_{m-1}) \in\mathbb R^{md\times 1},\\
\boldsymbol{u} &=(u_1;\ldots;u_m) \in\mathbb R^{mn\times 1},
\end{aligned}
\end{equation}
respectively, where $u_0$ denotes the state at the beginning of the window. Semicolons indicate vertical stacking of column vectors.

By recursively applying the discrete evolution map in \Cref{eq:discrete_dynamics} over the temporal window, the solution trajectory $\boldsymbol{u}$ can be expressed as a function of the initial state $u_0$ and the stochastic input $\boldsymbol{\xi}$. This naturally defines the window-wise solution operator
\[
\mathcal G:\mathbb R^{n\times 1}\times\mathbb R^{md\times 1}
\longrightarrow\mathbb R^{mn\times 1},\qquad
(u_0,\boldsymbol{\xi})\longmapsto\boldsymbol{u}.
\]
In the following subsection, we consider the problem of approximating this solution operator when only limited observations of the stochastic input are available.

\subsection{Operator Learning Under Limited Noise Observations}
We consider the setting in which the stochastic input $\boldsymbol{\xi}$ is available to the solution operator only through a finite set of observations. Let $b$ denote the observation budget per temporal window, with $b<md$. We introduce an observation operator
\[
\mathcal E_b:\mathbb R^{md\times 1}\longrightarrow\mathbb R^{b\times 1},
\qquad \boldsymbol z=\mathcal E_b(\boldsymbol{\xi}),
\]
where $\boldsymbol z$ is the observation vector encoding information about the underlying stochastic realization. The observation budget $b$ specifies the number of real-valued coefficients available for reconstructing the corresponding solution trajectory.

Given the initial state $u_0$ and the observation vector $\boldsymbol z$, we seek a parametric solution operator
\[
\mathcal G_\theta:\mathbb R^{n\times 1}\times\mathbb R^{b\times 1}
\longrightarrow\mathbb R^{mn\times 1}
\]
such that
\begin{equation} \label{eq:solution-operator} \widehat{\boldsymbol u} =\mathcal G_\theta(u_0,\boldsymbol z) \approx \mathcal G(u_0,\boldsymbol\xi), \end{equation}
where $\theta$ denotes the learnable parameters. The observation operator $\mathcal E_b$ maps the full window noise to $\boldsymbol z$. The learned solution operator $\mathcal G_\theta$ receives $(u_0,\boldsymbol z)$. The objective is to reconstruct the solution trajectory associated with the particular realization $\boldsymbol\xi$.

The observation operator and the learned solution operator can thus be jointly designed by minimizing the expected pathwise reconstruction error,
\begin{equation} \min_{\mathcal E_b\in S_b,\,\theta} \mathbb E_{(u_0,\boldsymbol\xi)} \left[ \left\| \mathcal G(u_0,\boldsymbol\xi) - \mathcal G_\theta \big(u_0,\mathcal E_b(\boldsymbol\xi)\big) \right\|_2^2 \right], \end{equation}
where $S_b$ denotes the admissible class of observation operators under budget $b$, and the subscript $(u_0,\boldsymbol\xi)$ indicates that the expectation is taken over the joint distribution of the initial state and the stochastic input.
This formulation couples the identification of noise information relevant to the solution dynamics with the approximation of the solution operator, and it is also related to recent studies on low-dimensional structures in neural network approximation \cite{parkinson2025relu}, but explicitly treats the observation subspace as a design variable.

For long-time prediction, the learned solution operator is applied autoregressively over successive temporal windows. Let $\boldsymbol\xi^{(q)}$ denote the stochastic input in the $q$th window. The predicted trajectory within this window is given by
\begin{equation}\label{eq:window_rollout} \widehat{\boldsymbol u}^{(q)} = \mathcal G_\theta \left( \widehat u_0^{(q)}, \mathcal E_b(\boldsymbol\xi^{(q)}) \right), \end{equation}
with the initial state of each subsequent window determined by
\[ \widehat u_0^{(q+1)} =\widehat u_m^{(q)}, \quad \widehat u_0^{(0)}=u_0. \]
Here, $\widehat u_m^{(q)}$ denotes the predicted terminal state of the $q$-th window. The entire trajectory is thus reconstructed from the initial state $u_0$ and a sequence of budget-constrained noise observations. To address the budget-constrained operator learning problem formulated above, we develop a tangent-aware noise compression and operator learning framework in the following section.

\section{Methodology} \label{sec:method}
In this section, we present TANCO, which integrates tangent-aware noise compression with a structure-informed neural operator augmented by a lightweight convolutional residual correction, followed by the corresponding offline calibration and online prediction procedures.
\subsection{Tangent-Aware Noise Compression}
\label{subsec:Tangent-Aware_Noise_Compression}
We begin by designing the noise observation operator. Given a budget of $b$ coefficients, which noise directions should be retained to best preserve the solution trajectory?  Inspired by gradient-based dimension reduction \cite{zahm2020gradient,constantine2014active}, we rank directions by the trajectory error incurred when they are discarded. For an orthonormal basis $U\in\mathbb R^{md\times b}$, the observations and the reconstructed noise are
\begin{equation}\label{eq:observation_operator} \boldsymbol z=U^\top\boldsymbol\xi,\quad \widetilde{\boldsymbol\xi}=U\boldsymbol z=P\boldsymbol\xi,\quad P=UU^\top. \end{equation}

\paragraph{\textbf{From perturbations to trajectory error}}
Fix $u_0$ and follow the zero-noise trajectory $\bar u_0=u_0$, $\bar u_{j+1}=F_j(\bar u_j,0)$. Let $R_j$ be the derivative of $u_j$ with respect to the full window input at $\boldsymbol\xi=0$, and let $E_j\boldsymbol\xi=\xi_j$ select the current noise increment. Substituting $\xi_j=E_j\boldsymbol\xi$ into \Cref{eq:discrete_dynamics} and differentiating at $\boldsymbol\xi=0$ gives
\begin{equation}\label{eq:tangent_recursion} R_0=0,\quad R_{j+1}=A_jR_j+B_jE_j,\quad (A_j,B_j)=(\partial_u F_j,\partial_\xi F_j)(\bar u_j,0). \end{equation}
For a perturbation $v$, recursion \Cref{eq:tangent_recursion} gives the state response $R_jv$ at each step. Stack the weighted responses $\sqrt{\omega_j}S_jR_jv$ into $J(u_0)v$, where $S_j$ selects state components and $\omega_j\geq0$ weights time steps. Summing their squared norms gives
\begin{equation}\label{eq:sensitivity_Gram_matrix} \|J(u_0)v\|_2^2=v^\top H(u_0)v,\quad H(u_0)=J(u_0)^\top J(u_0)=\sum_{j=1}^m\omega_j R_j^\top S_j^\top S_jR_j. \end{equation}
Weighting only $j=m$ targets the endpoint, while weighting all steps targets the trajectory.

By \Cref{eq:observation_operator}, compression discards $v=\boldsymbol\xi-\widetilde{\boldsymbol\xi}=Q\boldsymbol\xi$, where $Q=I-P$. Substituting this $v$ into \Cref{eq:sensitivity_Gram_matrix} and taking the conditional expectation gives
\[ \mathbb E\!\left[\|J(u_0)Q\boldsymbol\xi\|_2^2\mid u_0\right] =\operatorname{tr}\!\left(QH(u_0)Q\,\mathbb E[\boldsymbol\xi\boldsymbol\xi^\top\mid u_0]\right) =\operatorname{tr}\!\left(QH(u_0)Q\right), \]
where the last equality assumes an identity conditional second moment. For $N$ training windows, let
\[
\widehat H=N^{-1}\sum_{i=1}^N H(u_0^{(i)}).
\] Averaging the preceding identity and using cyclicity of the trace and $Q^2=Q$ yields the empirical linearized error
\begin{equation}\label{eq:column_space} \operatorname{tr}(Q\widehat H Q) =\operatorname{tr}(\widehat H Q) =\operatorname{tr}(\widehat H)-\operatorname{tr}(U^\top\widehat H U). \end{equation}
Only the last term depends on $U$. By Ky Fan maximum principle \cite{fan1949theorem}, the $b$ leading eigenvectors of $\widehat H$ maximize the captured trace and hence minimize \Cref{eq:column_space}.

\paragraph{\textbf{Modewise computation}}
To avoid an $md$-dimensional eigenproblem, restrict each observation direction to one spatial mode. For an orthonormal spatial basis $\{\phi_k\}$, let $D_k=I_m\otimes\phi_k$ embed the temporal coefficients $\boldsymbol\xi_k$ into the full input, so that $\boldsymbol\xi=\sum_k D_k\boldsymbol\xi_k$. Setting $v=D_kw$ in \Cref{eq:sensitivity_Gram_matrix} gives the modal response $J_kw=JD_kw$. Averaging its squared norm over the same training windows gives the $m\times m$ modal Gram matrix
\begin{equation}\label{eq:response} \widehat H_k=D_k^*\widehat H D_k =\frac1N\sum_{i=1}^N J_k(u_0^{(i)})^*J_k(u_0^{(i)}), \end{equation}
where $^{*}$ denotes the conjugate transpose. In modal coordinates, substitute
\[
U=[D_1U_1,\ldots,D_dU_d]
\]
into the captured trace in \Cref{eq:column_space}. Taking the trace sums the diagonal blocks, so \Cref{eq:response} gives
\begin{equation}\label{eq:modal_captured_trace} \operatorname{tr}(U^*\widehat H U) =\sum_k\operatorname{tr}(U_k^*D_k^*\widehat H D_kU_k) =\sum_k\operatorname{tr}(U_k^*\widehat H_kU_k). \end{equation}
Each $J_k$ still measures the response across all selected output modes.

\paragraph{\textbf{Endpoint anchor and budget allocation}}
For each retained mode, first reserve the direction that determines its linear terminal response. In the modal update $y_{j+1,k}=g_ky_{j,k}+\beta_kv_{j,k}$, the physical forcing is $\boldsymbol v_k=T_k\boldsymbol\xi_k$. Unrolling the update gives the noise contribution at step $m$:
\[ h_k^\top T_k\boldsymbol\xi_k =(T_k^*\overline h_k)^*\boldsymbol\xi_k,\quad h_k=\beta_k(g_k^{m-1},\ldots,g_k,1)^\top. \]
When $T_k^*\overline h_k\ne0$, normalize it to obtain the anchor $q_k$. With this column fixed, maximizing the $k$-th term of \Cref{eq:modal_captured_trace} over the remaining orthonormal columns selects the leading eigenvectors of $P_k^\perp\widehat H_kP_k^\perp$ on $q_k^\perp$, where $P_k^\perp=I_m-q_kq_k^*$. A mode with zero linear response uses $\widehat H_k$ directly.

For uncorrelated modal inputs with conditional second moments $\sigma_k^2 I_m$, a remaining direction with eigenvalue $\lambda_{k,\ell}$ has gain $\sigma_k^2\lambda_{k,\ell}$. Count each real mode once ($\chi_k=1$) and each complex-conjugate pair once ($\chi_k=2$). After reserving the anchors, maximize the total gain subject to $\sum_k \chi_kr_k\le b$, where $r_k$ includes the anchor when present. We enumerate feasible allocations to real modes and fill the remaining budget with the highest-gain complex pairs. Let $U_k$ denote the observation basis obtained for the $k$-th spatial mode. The corresponding noise observations and reconstruction are given by $\boldsymbol{z}_k=U_k^*\boldsymbol{\xi}_k$ and $\widetilde{\boldsymbol{\xi}}_k=U_k\boldsymbol{z}_k$, respectively. The real-valued representations of these modal observations are then concatenated into a global observation vector, which serves as the stochastic input to the learned solution operator introduced in the following subsection.

\subsection{Observation-Conditioned Neural Operator}
With the noise observation operator established in \Cref{subsec:Tangent-Aware_Noise_Compression}, we now construct the corresponding solution operator $\mathcal G_\theta$ in \Cref{eq:solution-operator}. As illustrated in \Cref{fig:teaser}, the proposed architecture combines a learned spectral evolution layer with a lightweight neural residual branch. The former exploits the structure of the governing dynamics to approximate the state evolution, while the latter compensates for interactions not adequately captured by the spectral representation.

\paragraph{\textbf{Learned spectral evolution layer}}
Given the observation vector $\boldsymbol z$, substituting the reconstructed noise $\widetilde{\boldsymbol\xi}=U\boldsymbol z$ from \Cref{eq:observation_operator} into the physical forcing transformation yields the reconstructed driving at the $j$-th time step,
\begin{equation}\label{eq:reconstructed_step_drive} 
    \widetilde v_j=E_jLU\boldsymbol z, 
\end{equation}
where $L$ is the window-wise linear transformation induced by the modal transformations $\{T_k\}_k$. In FNO \cite{li2021fourier}, the spectral convolution transforms latent features to Fourier space, mixes feature channels using a learned matrix at each retained low-frequency mode, and maps the result back to physical space by the inverse Fourier transform. We adopt this modewise parameterization to construct an evolution layer with separate terms for linear state propagation, nonlinear interactions, and stochastic forcing. Let $\mathcal F$ and $\mathcal F^{-1}$ denote the discrete Fourier transform and its inverse, respectively, and let $\mathcal N$ denote a prescribed nonlinear feature mapping adapted to the governing dynamics. For each spatial mode $k$, we define
\begin{equation}\label{eq:feature_mapping} s_{j+1,k}= a_k\mathcal F(\widehat u_j)_k +b_k^\top\mathcal F(\mathcal N(\widehat u_j))_k+\sum_{r=-1}^{1}c_{k,r}\mathcal F(\widetilde v_{j+r})_k+d_k, \end{equation}
where $a_k$, $b_k$, and $c_{k,r}$ are learnable modal weights, and $d_k$ is the modal bias. The temporal summation incorporates neighboring reconstructed driving terms into the state evolution, with zero padding outside the current window. Applying the inverse Fourier transform to \Cref{eq:feature_mapping} gives the structured spectral evolution operator
\begin{equation}\label{eq:structured_spectral_evolution} \mathcal M_{\theta_s} (\widehat u_j,\widetilde{\boldsymbol v};j) =\mathcal F^{-1}\big((s_{j+1,k})_k\big), \end{equation}
where $\theta_s=\{a_k,b_k,(c_{k,r})_{r=-1}^{1},d_k\}_k$. Although nonlinear in the input state, this parameterization remains affine in its learnable parameters, allowing their estimation through regularized least squares.

\paragraph{\textbf{Neural residual correction}}
A lightweight convolutional residual branch learns additional nonlinear responses to the reconstructed forcing. The reconstructed driving $\widetilde v_j$ in \Cref{eq:reconstructed_step_drive} is first lifted into a latent feature space through a pointwise convolution, followed by a Fourier-domain transformation and a nonlinear activation. The resulting features are projected back to the state space through another pointwise convolution, yielding the residual correction
\begin{equation} \label{eq:residual_correction} \mathcal C_{\theta_c}(\widetilde v_j) = w\,\mathcal P_c \left( \sigma\left( \mathcal K_c(\mathcal L_c(\widetilde v_j)) \right) \right), \end{equation}
where $\mathcal L_c$ and $\mathcal P_c$ denote the lifting and projection layers implemented by $1\times1$ convolutions, respectively, $\mathcal K_c$ denotes the spectral feature transformation, $\sigma$ is the GELU activation function, and $w$ is the residual scaling factor.

\paragraph{\textbf{Observation-conditioned solution operator}}
Combining the structured spectral evolution in \Cref{eq:structured_spectral_evolution} with the neural residual correction in \Cref{eq:residual_correction}, we obtain the complete state evolution rule
\begin{equation} \label{eq:complete_state_evolution_rule} \widehat u_{j+1} = \mathcal M_{\theta_s} (\widehat u_j,\widetilde{\boldsymbol v};j) + \mathcal C_{\theta_c}(\widetilde v_j), \quad \widehat u_0=u_0. \end{equation}
Starting from the initial state $u_0$, we recursively apply \Cref{eq:complete_state_evolution_rule} over the $m$ time steps of the window to construct the observation-conditioned solution operator in \Cref{eq:solution-operator}, we have
\begin{equation}\label{eq:window_output} \mathcal G_\theta(u_0,\boldsymbol z) = (\widehat u_1;\ldots;\widehat u_m) \in\mathbb R^{mn\times 1}, \end{equation}
where $\theta=(\theta_s,\theta_c)$ collects the learnable parameters of both branches. The calibration of these parameters and their integration with the noise observation mechanism are described in the following subsection.

\subsection{Offline Calibration and Online Prediction}
We now describe the offline calibration of the evolution operator and the noise observation basis, followed by the online reconstruction of solution trajectories under a prescribed observation budget.

\paragraph{\textbf{Offline calibration}}
We first fit the spectral evolution layer to the training trajectories using the full recorded driving. In this fit, the forcing features in \Cref{eq:feature_mapping} use $v_j=E_jL\boldsymbol{\xi}$ at each step. By collecting the modal features in \Cref{eq:feature_mapping} and the corresponding target states into a design matrix $X_k$ and a target vector $y_k$, respectively, the estimation of the modal parameters $\theta_{s,k}$ reduces to the regularized least-squares problem
\begin{equation}\label{eq:modal_least_squares} \min_{\theta_{s,k}} \|X_k\theta_{s,k}-y_k\|_2^2 +\rho\|\Lambda_k^{1/2}\theta_{s,k}\|_2^2, \end{equation}
where $\rho$ is the regularization parameter and $\Lambda_k=\operatorname{diag}(X_k^*X_k)$ accounts for differences in the magnitudes of the modal features. Solving the corresponding normal equations yields
\begin{equation}\label{eq:modal_ridge_solution} \theta_{s,k}=\left(X_k^*X_k+\rho\Lambda_k\right)^{-1}X_k^*y_k, \end{equation}
provided that the regularized coefficient matrix is nonsingular. We then use the fitted spectral map in the zero-noise tangent recursion \Cref{eq:tangent_recursion} to construct the modal Gram matrices and select the basis $U$ as in \Cref{subsec:Tangent-Aware_Noise_Compression}. With $U$ fixed, we reconstruct the training drives as $\widetilde v_j=E_jLUU^\top\boldsymbol{\xi}$ and fit the residual branch to the one-step errors of the spectral predictions,
\begin{equation}\label{eq:residual_calibration} \min_{\theta_c}\sum_{i,j} \left\| u_{j+1}^{(i)} -\mathcal M_{\theta_s}(u_j^{(i)},\widetilde{\boldsymbol v}^{(i)};j) -\mathcal C_{\theta_c}(\widetilde v_j^{(i)}) \right\|_2^2. \end{equation}
The observation basis and operator parameters are fixed before online prediction, with hyperparameters selected according to the trajectory reconstruction error on the validation set.

\paragraph{\textbf{Online prediction}}
For each temporal window, the observation operator compresses the stochastic input into $\boldsymbol z=U^\top\boldsymbol\xi$. Substituting the received observations into \Cref{eq:reconstructed_step_drive} gives the reconstructed driving, which is supplied to the evolution rule \Cref{eq:complete_state_evolution_rule}. In window $q$, the network returns the $m$ predicted states $\widehat{\boldsymbol u}^{(q)}=\mathcal G_\theta(\widehat u_0^{(q)},\boldsymbol z^{(q)})$ defined in \Cref{eq:window_output}. Its last state initializes the next window in \Cref{eq:window_rollout}. Concatenating these window outputs in time gives the full predicted trajectory.

\section{Further Theoretical Analysis} \label{sec:theory}
In this section, we establish the theoretical foundations of TANCO, addressing the optimality of tangent-aware noise observations, the stability of learned sensitivity geometry, and the consistency of linearized compression risk. We further characterize the fundamental information limits of trajectory reconstruction and derive end-to-end error bounds, including error propagation across successive temporal windows.

Fix the discretization and window length. Write $x=u_0$ and $Y_x(\boldsymbol{\xi})=W\mathcal G(x,\boldsymbol{\xi})$, where $W$ stacks the weighted selectors $\sqrt{\omega_j}S_j$ of \Cref{eq:sensitivity_Gram_matrix} block diagonally. All output errors below use this choice of target. Write $J_x=DY_x(0)$ for the noise derivative, $H=\mathbb E_x[J_x^*J_x]$, and $\|V\|_{L^2}=(\mathbb E[\|V\|_2^2])^{1/2}$. The observation basis is fixed when evaluating risk.

\subsection{Optimality of Tangent-Aware Noise Observations}
The budget in \Cref{eq:observation_operator} limits how many noise directions a shared linear observation can retain. The first step is to identify which directions minimize the linearized trajectory error. The trajectory Gram matrix ranks their contributions to that error and gives the residual risk at a given budget.

\begin{lemma}[Budget-constrained observation optimality]\label{lem:budget}
Suppose $\mathbb E[\boldsymbol{\xi}\boldsymbol{\xi}^*\mid x]=I_p$, $p=md$, and $\mathbb E[\|J_x\|_{\rm op}^2]<\infty$. For an orthogonal projector $P$ set $Q=I-P$ and $R_H(P)=\mathbb E[\|J_x Q\boldsymbol{\xi}\|_2^2]$. Then $R_H(P)=\operatorname{tr}(HQ)$. The minimum over orthogonal projectors of rank at most $b$ is $\sum_{i>b}\lambda_i(H)$, with the eigenvalues in decreasing order. Projection onto any leading $b$-dimensional eigenspace attains the minimum. The same formula holds for the average of the conditional risks over the calibration states with $H=\widehat H$ in \Cref{eq:column_space}.
\end{lemma}

\begin{proof}
Conditioning on $x$ gives
\[ \mathbb E[\|J_xQ\boldsymbol{\xi}\|_2^2\mid x]=\operatorname{tr}(QJ_x^*J_xQ). \]
Average over $x$ and use $Q^2=Q$. In an orthonormal eigenbasis $\{e_i\}_{i=1}^{p}$ of $H$, the captured trace is $\sum_i\lambda_i w_i$ with $w_i=\|Pe_i\|_2^2\in[0,1]$ and $\sum_i w_i=\operatorname{rank}P\le b$. Since $H$ is positive semidefinite, assigning unit weight to the first $b$ indices maximizes this sum. The corresponding spectral projector realizes these weights. Subtracting its captured trace from $\operatorname{tr}H$ gives the tail. A uniform average over the calibration states gives the empirical claim.
\end{proof}

\Cref{lem:budget} gives the optimum over all shared linear observations under the budget. The construction in \Cref{eq:response} adds a modewise constraint. Real-valued evolution ties conjugate frequencies together, and endpoint anchors reserve directions in selected modes. The allocation problem is therefore to distribute the remaining budget among the modes according to their marginal gains.

In the full Fourier basis of \Cref{eq:response}, assume the conditional second moment is block diagonal with blocks $\sigma_k^2 I_m$. Fix nonzero anchors $q_k$ in the prescribed modes and a budget covering them. Set $H_k=D_k^*HD_k$. Rank the free directions by decreasing eigenvalue of $H_k$ in each unanchored block and of $P_k^\perp H_k P_k^\perp$ restricted to $q_k^\perp$ in each anchored block. A direction with eigenvalue $\lambda$ has gain $\chi_k\sigma_k^2\lambda$ and costs $\chi_k$ real coefficients. These gains and costs determine how to allocate the budget left after reserving the anchors.

\begin{proposition}[Modewise optimization and endpoint preservation]\label{pr:mode}
Among modewise projectors respecting conjugate symmetry and the prescribed anchors, retaining the anchors and choosing feasible prefixes of the ranked directions with maximum total gain minimizes the linearized risk. Each anchored linear endpoint is recovered exactly for every input. If the retained space instead contains an estimate $\widehat a_k$ of the endpoint representer $a_k$, then, with $Q_k=I-U_kU_k^*$,
\begin{equation}\label{eq:anchor-defect} \mathbb E[|a_k^*Q_k\boldsymbol{\xi}_k|^2] =\sigma_k^2\|Q_ka_k\|_2^2 \le \sigma_k^2\|a_k-\widehat a_k\|_2^2 . \end{equation}
\end{proposition}

\begin{proof}
Write $Q_k=I-U_kU_k^*$. In full modal coordinates the conditional second moment of the discarded input has blocks $\sigma_k^2Q_k$. Tracing against the response Gram and averaging therefore gives the risk
\[ \sum_k\sigma_k^2\operatorname{tr}(H_k Q_k), \]
even if $H$ couples output responses from distinct input modes. In an anchored block the captured trace splits into the fixed term $q_k^*H_kq_k$ and the trace on the chosen subspace of $q_k^\perp$. Applying the weight argument of \Cref{lem:budget} on that complement yields the optimal prefix for each rank. Conjugate blocks of a real evolution have identical spectra and conjugate retained bases, hence both their gains and real costs are doubled. For fixed real-mode ranks the remaining pairs have equal cost, so taking their largest available gains is optimal (within a tie, take earlier indices first). Maximizing over the feasible real-mode ranks proves the budget claim. Finally the linear endpoint functional has representer $T_k^*\overline h_k$ in \Cref{subsec:Tangent-Aware_Noise_Compression}. Its inner product with $Q_k\boldsymbol{\xi}_k$ vanishes because $Q_kq_k=0$. A zero representer gives zero endpoint contribution for every input. For an estimated anchor, take the second moment of $a_k^*Q_k\boldsymbol{\xi}_k$ using the modal second moment. Since $Q_k\widehat a_k=0$, $Q_ka_k=Q_k(a_k-\widehat a_k)$, which proves \Cref{eq:anchor-defect}.
\end{proof}

\subsection{Stability of Learned Sensitivity Geometry}
The reference Gram determines the optimal observations. TANCO selects them from a calibrated model, so the relevant question is how Gram error affects the resulting observations. The reconstruction risk can remain near optimal even when individual directions are sensitive to perturbations. Stability of the retained subspace also depends on the spectral gap at the budget cutoff.

Let $\widetilde J_x$ be the learned tangent, $\widetilde H=\mathbb E_x[ \widetilde J_x^*\widetilde J_x]$, and $H_c$ the learned calibration Gram used to select observations. Let the root mean square tangent norm be $M=\big\|\|J_x\|_{\rm op}\big\|_{L^2}$, and let $e=\big\|\|\widetilde J_x-J_x\|_{\rm op}\big\|_{L^2}$, both finite. Set $\delta=(2M+e)e+\|H_c-\widetilde H\|_{\rm op}$. Let $P_*$ and $P_c$ maximize the captured trace for $H$ and $H_c$, respectively, over the same nonempty compact class of projectors of rank at most $b$. How much reconstruction risk does calibration add? \Cref{th:stability} bounds the excess $\mathcal E=R_H(P_c)-R_H(P_*)$ in terms of $\delta$.

\begin{theorem}[Sensitivity perturbation and near-optimality]\label{th:stability}
The calibration Gram satisfies $\|H_c-H\|_{\rm op}\le\delta$. Under the assumptions of \Cref{lem:budget}, $0\le\mathcal E\le 2b\delta$. For unrestricted rank-$b$ projectors with gap $\gamma=\lambda_b(H)-\lambda_{b+1}(H)>0$, the sharper bounds are
\begin{equation}\label{eq:gap-risk} \mathcal E\le \min\{2b\delta,4b\delta^2/\gamma\},\quad \|P_c-P_*\|_F\le 2\sqrt{2b}\,\delta/\gamma . \end{equation}
\end{theorem}

\begin{proof}
With $D_x=\widetilde J_x-J_x$, the difference of the Grams at $x$ is $J_x^*D_x+D_x^*J_x+D_x^*D_x$. Submultiplicativity and Cauchy--Schwarz after averaging bound its mean in operator norm by $2Me+e^2$. Adding the calibration discrepancy gives $\delta$. Write $E=H-H_c$. Optimality for $H_c$ yields
\[ \operatorname{tr}(H(P_*-P_c)) \le \operatorname{tr}(EP_*)-\operatorname{tr}(EP_c)\le 2b\delta , \]
since each projector trace of $E$ is a sum of at most $b$ Rayleigh quotients. Optimality for $H$ gives the lower bound. For the gap claim let $w_i=\|P_c e_i\|_2^2$ in a decreasing eigenbasis of $H$. Both ranks equal $b$, so $s=\sum_{i\le b}(1-w_i)=\sum_{i>b}w_i$. The trace loss is at least $(\lambda_b-\lambda_{b+1})s$, and
\[ \|P_c-P_*\|_F^2=2b-2\operatorname{tr}(P_cP_*)=2s. \]
To recover the second power of $\delta$, keep the projector difference inside the perturbation trace. Write $d_F=\|P_c-P_*\|_F$. The self-adjoint matrix $P_*-P_c$ has rank at most $2b$. Expanding it in its eigenbasis and applying Cauchy--Schwarz to its nonzero eigenvalues bounds $|\operatorname{tr}(E(P_*-P_c))|$ by $\delta\sqrt{2b}\,d_F$. Thus $\gamma d_F^2/2\le\mathcal E\le\delta\sqrt{2b}\,d_F$. If $d_F>0$, cancel it and substitute the resulting distance bound back into the upper bound for $\mathcal E$. For $d_F=0$ both losses vanish.
\end{proof}
The quadratic order in \Cref{eq:gap-risk} is attained already for one observation in two dimensions. Take $H=\operatorname{diag}(\gamma,0)$ and $H_c=\gamma uu^*$ with $u=(\cos\alpha,\sin\alpha)^\top$. The two eigenvalues of $H-H_c$ are $\pm\gamma|\sin\alpha|$, while projecting onto $u$ loses $\gamma\sin^2\alpha=\|H-H_c\|_{\rm op}^2/\gamma$. The gap-free risk bound permits ties at the budget cutoff. The gap enters when identifying the subspace itself, as in the angle comparison in \Cref{tab:gram_agreement}. For anchored designs the comparison uses the same prescribed anchors for both optimizations.

\paragraph{\textbf{Stepwise tangent estimate}}
The tangent error $e$ can itself be bounded from step derivatives. For a learned and a reference recursion of the form \Cref{eq:tangent_recursion}, evaluate each pair of Jacobians along its own zero-noise path from the same $x$. If $t_j=\|\widetilde R_j-R_j\|_{\rm op}$, subtraction gives $t_0=0$ and
\[ t_{j+1}\le \|\widetilde A_j\|_{\rm op}t_j+ \|\widetilde A_j-A_j\|_{\rm op}\|R_j\|_{\rm op} +\|\widetilde B_j-B_j\|_{\rm op}. \]
Here $\|E_j\|_{\rm op}=1$. Stacking the weighted responses bounds $e^2$ by $\sum_j\omega_j\|S_j\|_{\rm op}^2\mathbb E_x[t_j^2]$. For a step using neighboring increments as in \Cref{eq:feature_mapping}, the last summand in the recursion is replaced by the norm of the difference of the two direct derivatives with respect to the full window input.

\paragraph{\textbf{When the learned design preserves the modal ranks}}
There is a second possible source of instability in \Cref{pr:mode}: a small change in a marginal gain can move a pair of coefficients to a different mode. Consider the isotropic setting, with the same fixed anchors for the two Grams. For each feasible rank vector $r$, let $V(r)$ be the largest captured trace for $H$ with those ranks. If the maximizing vector $r_*$ is unique and its margin over every other vector exceeds $2b\delta$, the learned allocation also equals $r_*$. Indeed, replacing $H$ by $H_c$ changes each projector score by at most $b\delta$, hence changes each maximized score $V(r)$ by at most the same amount. Once the ranks agree, the anchor contributions cancel from the reference loss. On each anchor complement retaining $s_k$ free directions, the compression of $H_c-H$ has norm at most $\delta$. Applying \Cref{eq:gap-risk} there bounds the total excess by $4\delta^2\sum_k\chi_k s_k/\gamma_k$, where $\gamma_k>0$ is the local cutoff gap. The sum includes only partially retained free blocks: empty and full complements contribute zero. This identifies distinct conditions for stable allocation across modes and stable rotation within each mode.

\subsection{Consistency of Linearized Compression Risk}
\Cref{th:stability} controls the cost of using a learned Gram for the linearized objective. To use that result for trajectory reconstruction, we need to relate the linearized risk to the nonlinear error incurred by replacing $\boldsymbol{\xi}$ with $P\boldsymbol{\xi}$. For a fixed trajectory map $Y_x$, the two linearizations apply its derivative to the same discarded noise $Q\boldsymbol{\xi}$. The Gram design uses $DY_x(0)$, while Experiment IV evaluates the derivative of the learned evolution at the realized input $\boldsymbol{\xi}$. These choices correspond to $a=0$ and $a=\boldsymbol{\xi}$ in the bound below.

Set $v=Q\boldsymbol{\xi}$, $D=Y_x(\boldsymbol{\xi})-Y_x(P\boldsymbol{\xi})$, and $R_{\rm nl}=\|D\|_{L^2}^2$. For $a=0$ or $a=\boldsymbol{\xi}$, put $r_a=\|DY_x(a)v\|_{L^2}$. \Cref{lem:nonlinear} compares $r_a$ with the nonlinear root mean square error $\sqrt{R_{\rm nl}}$ using the remainder bounds below, where $L$ is the Lipschitz constant of $DY_x$.
\[ B_0=\frac L2\big\|(\|\boldsymbol{\xi}\|_2+\|P\boldsymbol{\xi}\|_2)\|v\|_2\big\|_{L^2}, \quad B_{\boldsymbol{\xi}}=\frac L2(\mathbb E[\|v\|_2^4])^{1/2}. \]
\vspace{-0.2in} 
\begin{lemma}[Nonlinear compression error bound]\label{lem:nonlinear}
Assume $DY_x$ is $L$-Lipschitz in operator norm on the convex hull of $0,P\boldsymbol{\xi},\boldsymbol{\xi}$ almost surely, with deterministic $L$ and $\mathbb E[\|\boldsymbol{\xi}\|_2^4]<\infty$. For either expansion point with $r_a<\infty$,
\[ |\sqrt{R_{\rm nl}}-r_a|\le B_a,\quad |R_{\rm nl}-r_a^2|\le 2r_aB_a+B_a^2. \]
Consequently, under scaling $\boldsymbol{\xi}=t\eta$ with fixed $P$, a common $L$ for $0\le t\le1$, and the stated moments for $\eta$, $t^{-2}R_{\rm nl}\to\mathbb E[\|J_x Q\eta\|_2^2]$ as $t\downarrow0$.
\end{lemma}

\begin{proof}
Integrating the derivative on $y_s=P\boldsymbol{\xi}+sv$ gives
\[ D-DY_x(a)v=\int_0^1(DY_x(y_s)-DY_x(a))v\,ds. \]
For $a=0$, convexity of the norm bounds $\|y_s\|_2$ by $(1-s)\|P\boldsymbol{\xi}\|_2+s\|\boldsymbol{\xi}\|_2$. For $a=\boldsymbol{\xi}$ the distance is exactly $(1-s)\|v\|_2$. Integrating and taking $L^2$ norms bounds the remainder by $B_a$ in both cases. The reverse triangle inequality gives the root-risk estimate. Multiplication by $\sqrt{R_{\rm nl}}+r_a\le 2r_a+B_a$ gives the squared-risk estimate. For $\boldsymbol{\xi}=t\eta$, $r_0=t\|J_x Q\eta\|_{L^2}$ and $B_0=O(t^2)$, giving the limit after division by $t^2$ in the squared-risk estimate.
\end{proof}

\subsection{Approximation and Reconstruction Guarantees}
For $P=UU^*$, the decoder receives $Z=(x,U^*\boldsymbol{\xi})$. Two targets associated with $Z$ play different roles. The conditional mean gives the smallest possible prediction error. The projected trajectory $Y_x(P\boldsymbol{\xi})$ gives a target one can evaluate by running the reference dynamics on reconstructed noise.

The nonlinear compression risk measures the error of the projected trajectory. The minimum risk for a decoder depends on how much of the discarded response is predictable from $Z$. For an affine response, this predictability determines how far the minimum risk lies below the spectral residual in \Cref{lem:budget}.

\begin{lemma}[Conditional-mean risk decomposition]\label{lem:info}
For $Y=Y_x(\boldsymbol{\xi})\in L^2$ let $g_*(Z)=\mathbb E[Y\mid Z]$. Every square-integrable observation-conditioned prediction $g(Z)$ satisfies
\[ \|Y-g(Z)\|_{L^2}^2 =\|Y-g_*(Z)\|_{L^2}^2+\|g_*(Z)-g(Z)\|_{L^2}^2 . \]
For affine $Y=c_x+J_x\boldsymbol{\xi}$ under \Cref{lem:budget}, the minimum risk is
\[ R_H(P)-\big\|J_x\mathbb E[Q\boldsymbol{\xi}\mid Z]\big\|_{L^2}^2 . \]
Thus any improvement on the spectral residual comes from predicting the discarded tangent response using the retained observations.
\end{lemma}

\begin{proof}
The conditional inner product of $Y-g_*(Z)$ and $g_*(Z)-g(Z)$ given $Z$ vanishes. Expand the squared error and average. The minimum is attained by $g_*$. In the affine case use $g(Z)=c_x+J_xP\boldsymbol{\xi}$ in the decomposition. Its residual is $J_xQ\boldsymbol{\xi}$ and $g_*(Z)-g(Z)=J_x\mathbb E[Q\boldsymbol{\xi}\mid Z]$. Substitution gives the second identity.
\end{proof}

The predictable part of the discarded noise in \Cref{lem:info} can exhaust the spectral residual. For example, let $z$ be standard normal and take $\boldsymbol{\xi}=(z,(z^2-1)/\sqrt{2})$ with the identity output. Its second moment is $I_2$, so the rank-one linearized risk is one. Yet observing the first coordinate determines the entire output. For conditionally standard Gaussian noise, the retained and discarded components are independent given $x$.

Let $\eta\mid x\sim\mathcal N(0,I_p)$ in real coordinates, $Y_t=Y_x(t\eta)$, and $Z_P=(x,P\eta)$ for $0<t\le1$. $R_H(P)=\operatorname{tr}(HQ)$ is evaluated for the unit-scale noise $\eta$. Define the optimal prediction risk over measurable square-integrable predictions by
\[ \mathcal B_t(P)=\inf_g\mathbb E[\|Y_t-g(Z_P)\|_2^2]. \]
Put $T_x=D^2Y_x(0)$ and let $\tau_x(Q)=\sum_{a} T_x[a,a]$, with the sum over an orthonormal basis of $\operatorname{ran}Q$. For a square-integrable $x$-dependent approximation $\widehat\tau_x$ to $\tau_x(Q)$, define the corrected decoder $g_{\rm corr}(Z_P)=Y_x(tv)+t^2\widehat\tau_x/2$, where $v=P\eta$. \Cref{th:gaussian-limit} compares both decoders with $\mathcal B_t(P)$ as the noise amplitude $t$ tends to zero.

\begin{theorem}[Gaussian small-noise information limit]\label{th:gaussian-limit}
Suppose $Y_x(0)\in L^2$, $\mathbb E_x[\|J_x\|_{\rm op}^2]<\infty$, and $Y_x$ is three times continuously differentiable with uniformly bounded second and third noise derivatives. As $t\downarrow0$, uniformly over orthogonal projectors $P$,
\begin{equation}\label{eq:bayes-tail} \mathcal B_t(P)=t^2R_H(P)+O(t^4),\quad \inf_{\operatorname{rank}P\le b}\mathcal B_t(P) = t^2\sum_{i>b}\lambda_i(H)+O(t^4). \end{equation}
The projected solver has excess risk
\begin{equation}\label{eq:curvature-cost} \mathbb E[\|Y_t-Y_x(tP\eta)\|_2^2]-\mathcal B_t(P) =\frac14 t^4\mathbb E_x[\|\tau_x(Q)\|_2^2]+O(t^5). \end{equation}
The corrected decoder satisfies
\begin{equation}\label{eq:corrected-decoder} \mathbb E[\|Y_t-g_{\rm corr}(Z_P)\|_2^2]-\mathcal B_t(P) \le \big(\frac12 t^2\|\widehat\tau_x-\tau_x(Q)\|_{L^2}+C t^3\big)^2 , \end{equation}
where $C$ depends only on the third-derivative bound and the sixth noise moment. The exact curvature correction therefore reduces the excess over the information limit to $O(t^6)$.
\end{theorem}

\begin{proof}
Write $v=P\eta$, $w=Q\eta$, and let $\Pi$ denote conditional expectation given $Z_P$, an orthogonal projection in output $L^2$. Given $x$, $v$ and $w$ are independent centered Gaussians on their respective subspaces. Taylor expansion gives
\[ Y_t=Y_x(0)+tJ_x\eta+\frac12t^2 T_x[\eta,\eta]+r_t, \quad \|r_t\|_{L^2}\le\frac16 t^3\sup\|D^3Y\|\, (\mathbb E[\|\eta\|_2^6])^{1/2}. \]
The same bound holds at $v$ since $\|v\|_2\le\|\eta\|_2$. By Gaussian independence, $\Pi T_x[\eta,\eta]=T_x[v,v]+\tau_x(Q)$ and $(I-\Pi)J_x\eta=J_xw$. In particular the definition of $\tau_x(Q)$ is basis independent. The remaining centered quadratic term $2T_x[v,w]+T_x[w,w]-\tau_x(Q)$ is even under simultaneous sign reversal of $(v,w)$, whereas $J_xw$ is odd. Their expected inner product vanishes. Squaring the $L^2$ norm of $(I-\Pi)Y_t$ therefore gives $t^2\mathbb E[\|J_xw\|_2^2]+O(t^4)$. The derivative bounds, the Gaussian moments and contractivity of $I-\Pi$ make the remainder uniform in $P$. Taking the infimum and using \Cref{lem:budget} gives \Cref{eq:bayes-tail}.

For \Cref{eq:curvature-cost}, apply $\Pi$ to the expansion and subtract the expansion at $v$. The constant and linear terms cancel, leaving
\[ \Pi Y_t-Y_x(tv)=\frac12t^2\tau_x(Q)+O_{L^2}(t^3). \]
By \Cref{lem:info} the excess risk is exactly the squared $L^2$ norm of this difference. Expanding that square gives the asserted coefficient.

Finally, subtract $t^2\widehat\tau_x/2$ from the conditional mean correction above. The triangle inequality gives $\|\Pi Y_t-g_{\rm corr}(Z_P)\|_{L^2}\le \frac12t^2\|\tau_x(Q)-\widehat\tau_x\|_{L^2}+Ct^3$. Squaring and applying \Cref{lem:info} yields \Cref{eq:corrected-decoder}.
\end{proof}

For example, take scalar output $Y(\boldsymbol{\xi})=\|Q\boldsymbol{\xi}\|_2^2$ with $P$ fixed. The projected solver returns zero, whereas the conditional mean equals $t^2\operatorname{rank}Q$. The excess risk is exactly $t^4(\operatorname{rank}Q)^2$, so the fourth-order term in \Cref{eq:curvature-cost} can be attained. Combining \Cref{eq:gap-risk,eq:bayes-tail,eq:curvature-cost}, the projected solver using the unrestricted learned rank-$b$ design lies within $4bt^2\delta^2/\gamma+O(t^4)$ of the best nonlinear decoder over all shared linear observations of that budget.

This comparison concerns the reference solver driven by the projected noise. TANCO uses calibrated updates with the same projected input. Comparing the two trajectories isolates the accumulation of one-step approximation errors within a window. 

Let $s_0=x$ and let $s_j$ be the reference states driven by $P\boldsymbol{\xi}$. Write $f_j(\cdot,Z)$ for the learned step in \Cref{eq:complete_state_evolution_rule} with this reconstructed drive. For deterministic stepwise Lipschitz bounds $K_j$ and defect bounds $d_j$, define
\[ a_0=0,\quad a_{j+1}=K_j a_j+d_j,\quad A=\bigg(\sum_{j=1}^m\omega_j\|S_j\|_{\rm op}^2 a_j^2\bigg)^{1/2}. \]Here $A$ accumulates the local defects across the window. To compare with the full trajectory, \Cref{th:decoder} also accounts for the discarded noise.

\begin{theorem}[Single-window reconstruction bound]\label{th:decoder}
If each $f_j$ is $K_j$-Lipschitz in the state on the relevant states and $\|f_j(s_j,Z)-s_{j+1}\|_{L^2}\le d_j$, then $g_\theta(Z)=W\mathcal G_\theta(x,U^*\boldsymbol{\xi})$ satisfies
\[ \|g_\theta(Z)-Y_x(P\boldsymbol{\xi})\|_{L^2}\le A,\quad \|g_\theta(Z)-Y\|_{L^2}\le A+\sqrt{R_{\rm nl}} . \]
For $P=P_c$, under the assumptions of \Cref{th:stability,lem:nonlinear}, we obtain the end-to-end bound
\begin{equation} \label{eq:last_upper_bound}
    \|g_\theta(Z)-Y\|_{L^2}\le A + B_0 + \sqrt{R_H(P_*)+2b\delta}.
\end{equation}
\end{theorem}

\begin{proof}

Set $e_j=\|\widehat u_j-s_j\|_{L^2}$. Since $\widehat u_0=s_0=x$, we have $e_0=a_0=0$. Comparing the two updates at the same observation $Z$ gives
\[
\begin{aligned}
e_{j+1}
&\le \|f_j(\widehat u_j,Z)-f_j(s_j,Z)\|_{L^2}
     +\|f_j(s_j,Z)-s_{j+1}\|_{L^2} \\
&\le K_j e_j+d_j .
\end{aligned}
\]
The recursion for $a_j$ now gives $e_j\le a_j$ by induction. Since $W$ acts on the $j$th state by $\sqrt{\omega_j}S_j$,
\[
\begin{aligned}
\|g_\theta(Z)-Y_x(P\boldsymbol{\xi})\|_{L^2}^2
&=\sum_{j=1}^m\omega_j\,\mathbb E[\|S_j(\widehat u_j-s_j)\|_2^2] \\
&\le\sum_{j=1}^m\omega_j\|S_j\|_{\rm op}^2 e_j^2\le A^2 .
\end{aligned}
\]
Taking square roots and adding $\|Y_x(P\boldsymbol{\xi})-Y\|_{L^2}=\sqrt{R_{\rm nl}}$ gives the full-trajectory bound by the triangle inequality. For $P=P_c$, apply \Cref{lem:nonlinear} at $a=0$ and then \Cref{th:stability} to obtain
\[
\sqrt{R_{\rm nl}}\le B_0+r_0
=B_0+\sqrt{R_H(P_c)}
\le B_0+\sqrt{R_H(P_*)+2b\delta}.
\]
Substitution gives \Cref{eq:last_upper_bound}.
\end{proof}

In autoregressive rollout, each window inherits the preceding endpoint error.

\begin{proposition}[Autoregressive error propagation]\label{pr:rollout}
In \Cref{eq:window_rollout} let the learned endpoint map in window $q$ be $C_q$-Lipschitz in its initial state at fixed observation, with deterministic $C_q$. Let $h_q$ bound its $L^2$ endpoint error when started at the true state. From the exact initial state, the $L^2$ endpoint error after $N$ windows is at most
\[ \sum_{q=0}^{N-1}h_q\prod_{i=q+1}^{N-1}C_i . \]
One may take $h_q$ from \Cref{th:decoder} with the endpoint selector and the actual observation projector for that window.
\end{proposition}

\begin{proof}

Write $x_q$ and $\widehat x_q$ for the true and predicted initial states of window $q$, and $\Phi_q(\cdot,z_q)$ for its learned endpoint map at the realized observation $z_q$. With $e_q=\|\widehat x_q-x_q\|_{L^2}$, the rollout satisfies
\[
\begin{aligned}
e_{q+1}
&=\|\Phi_q(\widehat x_q,z_q)-x_{q+1}\|_{L^2} \\
&\le \|\Phi_q(\widehat x_q,z_q)-\Phi_q(x_q,z_q)\|_{L^2}
     +\|\Phi_q(x_q,z_q)-x_{q+1}\|_{L^2} \\
&\le C_q e_q+h_q .
\end{aligned}
\]
Set $D_{r,N}=\prod_{i=r}^{N-1}C_i$, with $D_{N,N}=1$. Since $D_{q,N}=C_qD_{q+1,N}$ and $e_0=0$, summing the weighted recursion gives
\[
e_N=\sum_{q=0}^{N-1}(D_{q+1,N}e_{q+1}-D_{q,N}e_q)
\le\sum_{q=0}^{N-1}D_{q+1,N}h_q .
\]
This argument permits dependent windows.
\end{proof}

The experiments below evaluate the three contributions to the reconstruction bound through Gram agreement, nonlinear compression risk, and end-to-end trajectory error.

\section{Numerical Experiments} \label{sec:experiment}
In this section, we conduct four sets of numerical experiments to evaluate TANCO from both empirical and theoretical perspectives. We first assess its end-to-end trajectory reconstruction performance under finite observation budgets, followed by an investigation of the efficiency and cross-operator transferability of its noise representation. We then examine the recovery of the noise sensitivity geometry of the reference dynamics and finally validate the linearized compression risk against the actual nonlinear compression risk.

\subsection{Experiment I: End-to-End Path Reconstruction}

\paragraph{\textbf{Baselines, benchmarks and implementation details}}
We evaluate TANCO on six benchmark configurations from SPDEBench \cite{zhu2025spdebench}, spanning four representative SPDEs described in \Cref{subsec:SPDEs}: the stochastic Korteweg--de Vries (KdV) equation, the two-dimensional stochastic Navier--Stokes (NS) equations, the stochastic quantization equation ($\Phi^4_1$), and the one-dimensional Kardar--Parisi--Zhang (KPZ) equation. These configurations cover different initial conditions, noise covariance structures, and forcing intensities. We compare TANCO with six operator learning methods: FNO \cite{li2021fourier}, DLR-Net \cite{gong2023deep}, Galerkin Transformer (GT) \cite{cao2021choose}, NSPDE \cite{salvi2022neural}, DeepONet \cite{lu2021learning}, and NORS \cite{hu2022neural}. All methods start from the same true initial frame. TANCO encodes the full realized noise in each window of eight saved time steps and sends one vector of real coefficients. The decoder reconstructs the drive in the shared basis and advances from its own predictions, using an overlapping final window. Each baseline receives the full realized noise for the entire trajectory and predicts all frames in one pass. \Cref{app:model_parameter_counts} reports model parameter counts for all six configurations. All experiments are conducted on a single NVIDIA GeForce RTX 4090 GPU (24GB). Details of data partitioning and model selection are provided in \Cref{app:dataset}.

\paragraph{\textbf{Evaluation metrics}}
We quantify the reconstruction accuracy using the relative $L^2$ error over the entire spatiotemporal trajectory, averaged over the test set, which could be defined as
\begin{equation} \mathrm{Rel.} L^2 = \frac{1}{N_{\mathrm{test}}} \sum_{i=1}^{N_{\mathrm{test}}} \frac{\|\widehat{u}^{(i)}-u^{(i)}\|_{L^2}} {\|u^{(i)}\|_{L^2}}, \end{equation}
where $\widehat{u}^{(i)}$ and $u^{(i)}$ denote the reconstructed and reference trajectories respectively, and the $L^2$ norm is taken over all spatial and reconstructed temporal grid points.

\begin{table}[t]
\centering
\caption{Comparison of TANCO with six operator learning baselines on six SPDE benchmarks. Errors are averaged over 180 test trajectories per configuration and reported as the mean $\pm$ sample standard deviation across seeds 100, 200, and 300. Per-window observation budgets are listed in \Cref{app:observation_budgets}. In each column, the lowest mean error is shown in \textbf{bold} and the second lowest is \underline{underlined}.}
\label{tab:main_results}
\small
\setlength{\tabcolsep}{3pt}
\begin{tabular*}{\linewidth}{@{\extracolsep{\fill}}lcccccc@{}}
\toprule
& \multicolumn{2}{c}{KdV}
& \multicolumn{1}{c}{NS}
& \multicolumn{2}{c}{$\Phi^4_1$}
& \multicolumn{1}{c}{KPZ} \\
\cmidrule(lr){2-3}
\cmidrule(lr){4-4}
\cmidrule(lr){5-6}
\cmidrule(lr){7-7}
Method
& \shortstack{$Q$-Wiener}
& \shortstack{Cylindrical}
& \shortstack{$Q$-Wiener}
& $\sigma=0.1$
& $\sigma=1$
& $\sigma=1,\lambda=0.5$ \\
\midrule

FNO
& \err{6.10e-03}{2.65e-04}
& \err{6.23e-02}{1.44e-03}
& \err{9.02e-02}{4.38e-02}
& \err{3.19e-02}{9.58e-04}
& \err{1.85e-01}{3.25e-03}
& \err{1.42e-01}{1.28e-03} \\
\addlinespace[7pt]

DLR-Net
& \secondbesterr{2.95e-03}{2.48e-04}
& \err{4.62e-02}{1.56e-03}
& \secondbesterr{1.92e-02}{2.30e-04}
& \secondbesterr{1.48e-02}{1.24e-03}
& \secondbesterr{4.69e-02}{4.74e-03}
& \err{4.79e-02}{2.81e-03} \\
\addlinespace[7pt]

GT
& \err{1.33e-02}{1.19e-03}
& \err{9.91e-02}{2.41e-04}
& \err{3.53e-01}{2.70e-03}
& \err{8.26e-02}{1.31e-03}
& \err{4.52e-01}{1.21e-02}
& \err{4.08e-01}{6.37e-03} \\
\addlinespace[7pt]

NSPDE
& \err{6.91e-01}{7.99e-02}
& \err{2.52e-01}{2.95e-02}
& \err{1.36e-01}{2.27e-03}
& \err{3.03e-02}{4.28e-03}
& \err{9.30e-02}{7.90e-03}
& \err{9.30e-02}{1.37e-02} \\
\addlinespace[7pt]

DeepONet
& \err{8.36e-03}{8.67e-05}
& \err{1.73e-01}{8.30e-04}
& \err{4.93e-01}{2.47e-03}
& \err{1.33e-01}{9.17e-04}
& \err{7.63e-01}{3.74e-03}
& \err{6.73e-01}{4.47e-03} \\
\addlinespace[7pt]

NORS
& \err{3.66e-03}{4.51e-04}
& \secondbesterr{4.00e-02}{1.08e-03}
& \err{1.94e-02}{1.61e-04}
& \err{1.88e-02}{5.63e-04}
& \err{8.77e-02}{5.13e-04}
& \secondbesterr{2.49e-02}{6.79e-04} \\

\midrule
\addlinespace[7pt]
\textbf{TANCO}
& \besterr{5.63e-06}{9.17e-11}
& \besterr{1.39e-03}{1.08e-07}
& \besterr{1.64e-02}{4.39e-06}
& \besterr{7.09e-03}{2.28e-11}
& \besterr{2.56e-02}{4.88e-10}
& \besterr{7.92e-03}{2.71e-07} \\
\addlinespace[2pt]
\bottomrule
\end{tabular*}
\end{table}

\Cref{tab:main_results} shows that TANCO achieves the lowest mean relative $L^2$ error across all six benchmark configurations. For $Q$-Wiener KdV, TANCO transmits 132 real coefficients per eight steps and achieves a mean whole-trajectory relative $L^2$ error of $5.63\times10^{-6}$, about $1/524$ of the error of DLR-Net ($2.95\times10^{-3}$), the best full-noise baseline. The corresponding error reductions relative to the best baselines are a factor of 29 for cylindrical KdV and 14.6\% for two-dimensional NS.

These results demonstrate the effectiveness of combining structured spectral evolution with dynamics-informed noise observations across diverse stochastic dynamics, with consistently small variations across random seeds. An additional ablation study in \Cref{app:ablation} confirms the complementary contributions of dynamics-informed observations, neural residual correction, and endpoint anchoring.

\subsection{SPDE Benchmarks} \label{subsec:SPDEs}
The selected benchmarks encompass four classes of SPDEs with distinct mathematical structures, including dispersive, fluid, reaction--diffusion, and nonlinear growth dynamics. Together, they provide a diverse testbed for investigating the interplay between stochastic forcing and nonlinear evolution. We briefly introduce the governing equations and their corresponding benchmark configurations below.

\subsubsection{Example 1: Stochastic Korteweg--de Vries Equation}
The stochastic Korteweg--de Vries (KdV) equation describes nonlinear dispersive wave dynamics under stochastic forcing. We consider the equation on the spatial domain $\Omega=[0,1)$ with periodic boundary conditions,
\begin{equation}
\begin{cases}
\partial_t u+\partial_x^3u =6u\partial_xu+\sigma\xi, & (t,x)\in(0,T]\times\Omega,\\
u(0,x)=u_0(x), & x\in\Omega,
\end{cases}
\end{equation}
where the third-order spatial derivative governs wave dispersion, the quadratic nonlinearity accounts for nonlinear convection, and $\xi$ denotes the stochastic forcing with intensity $\sigma$. We consider two benchmark configurations with $T=0.05$ and $\sigma=0.1$: one driven by a $Q$-Wiener process with a fixed initial condition, and the other driven by a cylindrical Wiener process with varying initial conditions. These configurations allow us to assess trajectory reconstruction under different spatial noise correlation structures and initial state variability.

\begin{figure}[htbp]
    \centering
    \includegraphics[width=\textwidth]{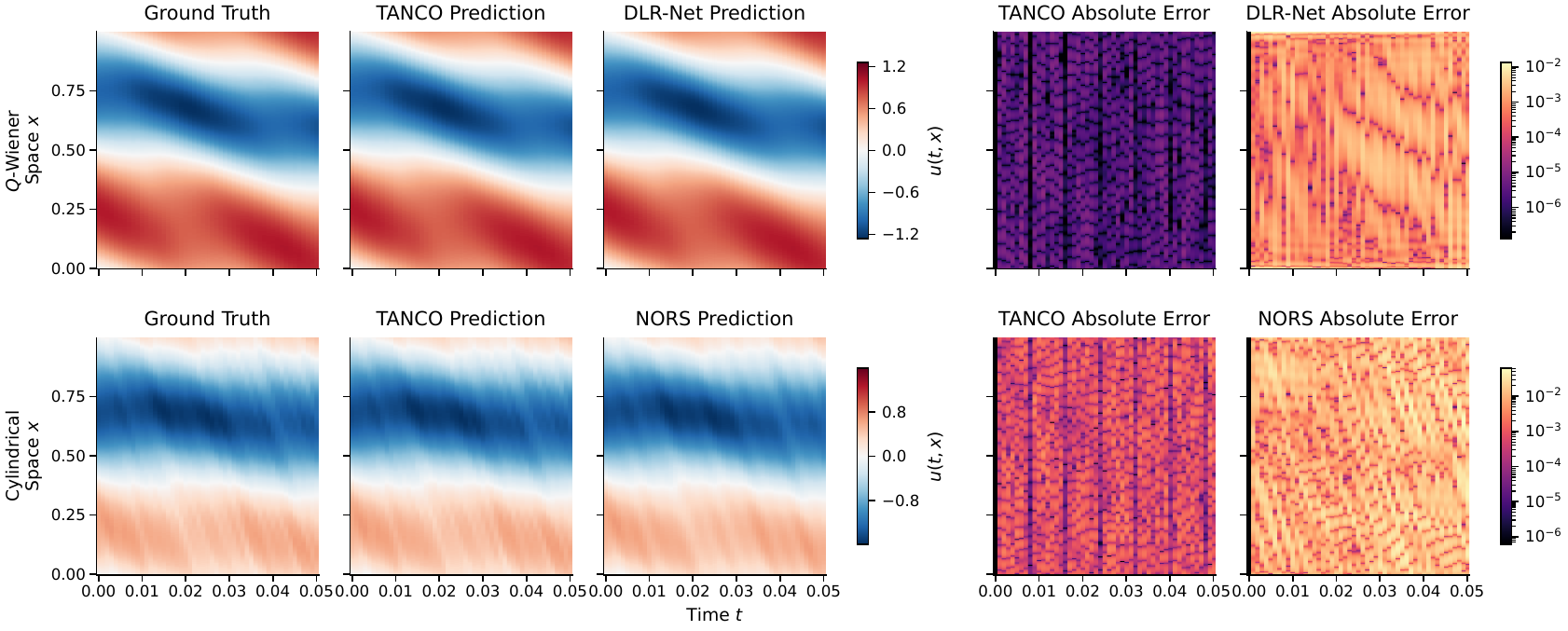}
    \vspace{-0.2in} 
    \caption{Spatiotemporal reconstructions and pointwise absolute errors for the stochastic KdV equation under $Q$-Wiener (top) and cylindrical (bottom) noise. Absolute errors are shown on a logarithmic scale.}
    \label{fig:kdv_results}
\end{figure}

\Cref{fig:kdv_results} compares the spatiotemporal reconstructions of TANCO with those of the second-best method in each configuration, namely DLR-Net for $Q$-Wiener noise and NORS for cylindrical noise. While all methods capture the overall wave propagation patterns, TANCO yields substantially smaller pointwise errors throughout the spatiotemporal domain, despite using reduced noise observations.

\subsubsection{Example 2: Two-dimensional Stochastic Navier--Stokes Equation}
While the KdV equation characterizes nonlinear dispersive wave propagation, we now turn to two-dimensional incompressible fluid dynamics governed by the stochastic Navier--Stokes (NS) equation. In vorticity form, the equation reads
\begin{equation}
\begin{cases}
\partial_t\omega+\boldsymbol{u}\cdot\nabla\omega =\nu\Delta\omega+f+\sigma\xi, & (t,\boldsymbol{x})\in(0,T]\times\Omega,\\[3pt]
 \omega(0,\boldsymbol{x})=\omega_0(\boldsymbol{x}), & \boldsymbol{x}\in\Omega,
\end{cases}
\end{equation}
where $\boldsymbol{x}=(x_1,x_2)$ denotes the spatial coordinates, $\omega$ is the vorticity, $\boldsymbol{u}$ is the incompressible velocity field recovered through the Biot--Savart law, $\nu$ is the kinematic viscosity, and $f$ is the deterministic forcing. We consider the spatial domain $\Omega=[0,1)^2$ with periodic boundary conditions and a terminal time of $T=1$. Unlike the dispersive KdV equation, the NS equation combines nonlinear advection with viscous dissipation under stochastic forcing.

\begin{figure}[htbp]
    \centering
    \includegraphics[width=\textwidth]{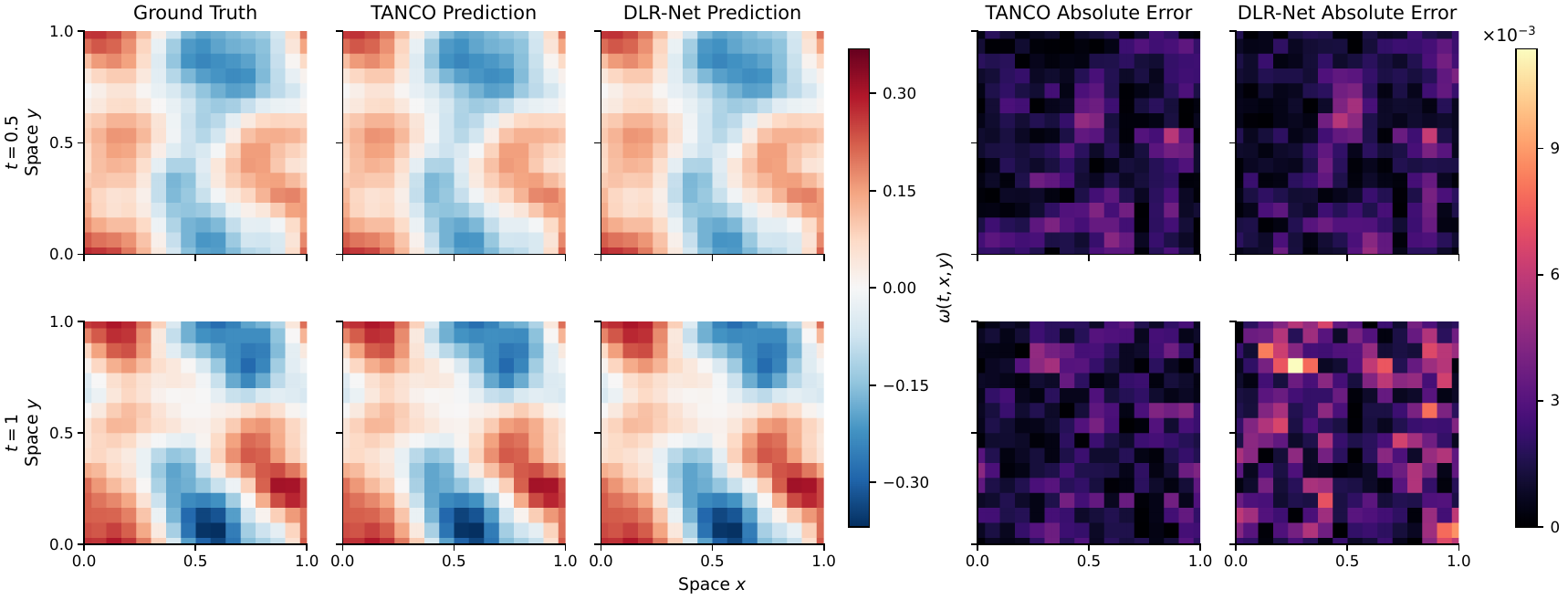}
    \vspace{-0.2in} 
    \caption{Spatiotemporal reconstructions and pointwise absolute errors for the two-dimensional stochastic Navier--Stokes equation at selected time instants.}
    \label{fig:ns_results}
\end{figure}

\Cref{fig:ns_results} compares the reconstructed vorticity fields of TANCO and DLR-Net, the second-best method for this benchmark. Despite receiving only reduced noise observations, TANCO achieves a lower trajectory reconstruction error than DLR-Net, which has access to the full stochastic forcing. Together with the KdV results, this demonstrates the effectiveness of TANCO beyond one-dimensional dispersive dynamics, extending to two-dimensional dissipative fluid dynamics.

\subsubsection{Example 3: Dynamical \texorpdfstring{$\Phi^4_1$}{Phi(4,1)} Model}
The preceding benchmarks cover dispersive waves and incompressible flow. We now turn to one-dimensional stochastic reaction--diffusion, governed by the stochastic Ginzburg--Landau equation
\begin{equation}
\begin{cases}
\partial_t u-\partial_x^2u=-u^3+\sigma\xi, & (t,x)\in(0,T]\times\Omega,\\
u(0,x)=u_0(x), & x\in\Omega,
\end{cases}
\end{equation}
where the diffusion term induces spatial smoothing, the cubic nonlinearity governs the local self-interaction of the scalar field, and $\xi$ denotes space-time white noise. We consider the periodic spatial domain $\Omega=[0,1)$ with a terminal time of $T=0.05$. The driving noise is approximated by a truncated cylindrical Wiener process with truncation degree $J=32$. Two noise intensities, $\sigma=0.1$ and $\sigma=1$, are considered to investigate the reconstruction performance of TANCO under different levels of stochastic forcing.

\begin{figure}[htbp]
    \centering
    \includegraphics[width=\textwidth]{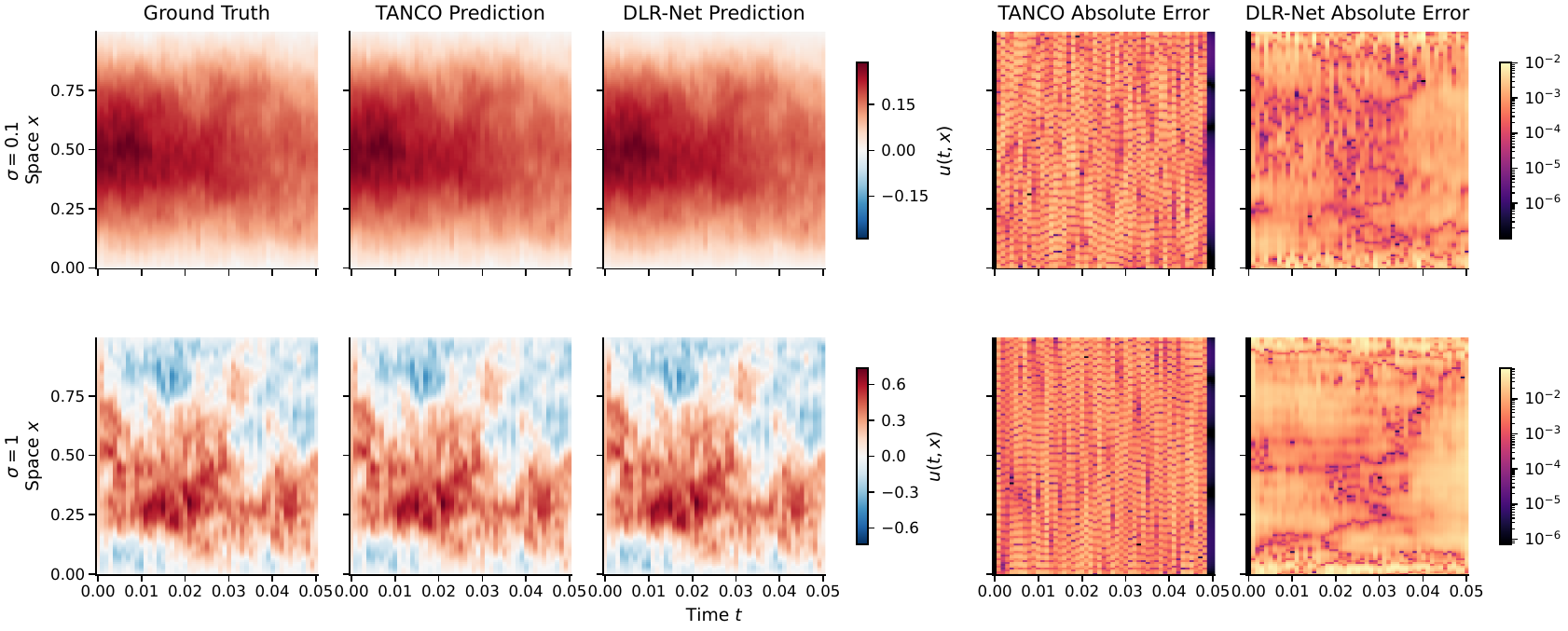}
    \vspace{-0.2in} 
    \caption{Spatiotemporal reconstructions and pointwise absolute errors for the dynamical $\Phi^4_1$ model with noise intensities $\sigma=0.1$ (top) and $\sigma=1$ (bottom). Absolute errors are shown on a logarithmic scale.}
    \label{fig:phi_results}
\end{figure}

\Cref{fig:phi_results} compares TANCO with DLR-Net, the second-best method at both noise intensities. As the noise intensity increases, the solution exhibits more pronounced spatiotemporal fluctuations. TANCO accurately reproduces these fluctuations and maintains lower reconstruction errors, with a more pronounced advantage in the strongly forced regime. These results demonstrate that dynamics-informed noise observations can retain the information necessary to reconstruct irregular solution trajectories even under stronger stochastic forcing.

\subsubsection{Example 4: Kardar--Parisi--Zhang Equation}
In contrast to the preceding nonsingular SPDEs, our final benchmark considers the one-dimensional Kardar--Parisi--Zhang (KPZ) equation, a prototypical singular SPDE describing stochastic interface growth. The equation is formally given by
\begin{equation}
\begin{cases}
\partial_t h-\partial_x^2h =\lambda(\partial_xh)^2+\sigma\xi, & (t,x)\in(0,T]\times\Omega,\\
h(0,x)=h_0(x), & x\in\Omega,
\end{cases}
\end{equation}
where $h$ represents the interface height, $\lambda$ controls the strength of the nonlinear growth term, and $\xi$ denotes space-time white noise. The singularity of the gradient-squared term necessitates renormalization to obtain a well-defined solution. We consider the renormalized KPZ dataset from SPDEBench on $\Omega=[0,1)$ with periodic boundary conditions, a terminal time of $T=0.05$, nonlinear coupling strength $\lambda=0.5$, noise intensity $\sigma=1$, and noise truncation degree $J=32$. This benchmark extends our investigation of dynamics-informed noise observations to singular stochastic dynamics with derivative-dependent nonlinearities.

\begin{figure}[htbp]
    \centering
    \includegraphics[width=\textwidth]{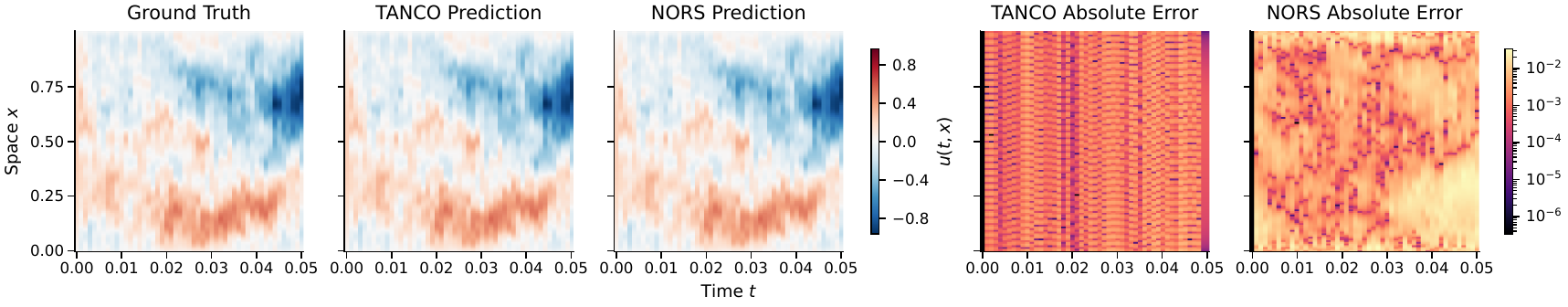}
    \vspace{-0.3in} 
    \caption{Spatiotemporal reconstructions and pointwise absolute errors for the renormalized KPZ equation with $\sigma=1$ and $\lambda=0.5$. Absolute errors are shown on a logarithmic scale.}
    \label{fig:kpz_results}
\end{figure}

\Cref{fig:kpz_results} compares TANCO with NORS, the second-best method for the KPZ benchmark. Although both methods capture the overall evolution of the solution, TANCO better resolves the local spatiotemporal fluctuations and exhibits smaller and more spatially uniform reconstruction errors. Quantitatively, TANCO reduces the relative trajectory error by approximately 68\% compared with NORS. Together with the preceding results, this demonstrates the effectiveness of TANCO across a broad range of stochastic dynamics, extending from nonsingular evolution equations to singular SPDEs.

\vspace{-0.1in} 
\subsection{Experiment II: Observation Efficiency and Cross-Operator Transfer}
Following the end-to-end evaluation, we investigate the contribution of dynamics-informed noise observations to reconstruction accuracy under limited observation budgets and their transferability across operator architectures.

\subsubsection{Observation Efficiency}
\begin{figure}[htbp]
    \centering
    \includegraphics[width=0.75\textwidth]{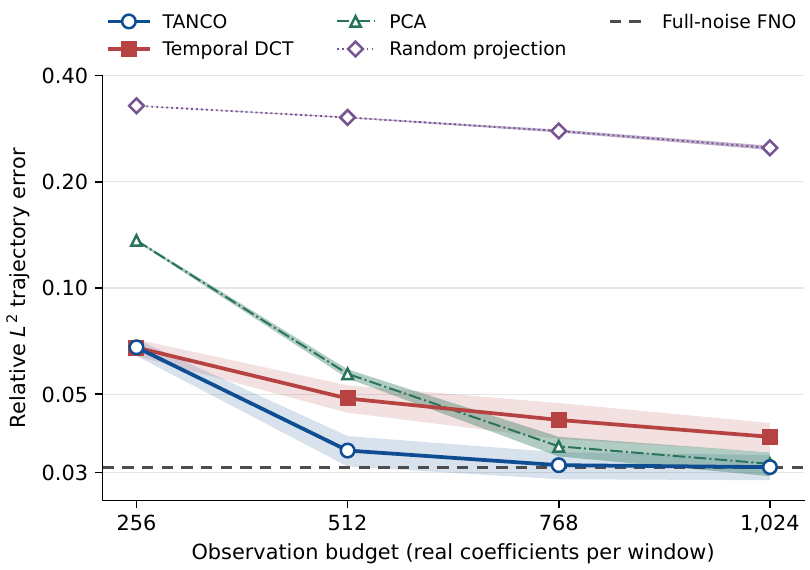}
    \vspace{-0.1in} 
    \caption{Relative $L^2$ trajectory errors for different noise observation strategies under varying observation budgets on the two-dimensional stochastic NS benchmark. The dashed horizontal line represents the full-noise FNO error, and shaded regions indicate one standard deviation over three random seeds.}
    \label{fig:fno-observation-efficiency}
\end{figure}

We evaluate TANCO against temporal DCT \cite{ahmed1974discrete}, PCA \cite{hotelling1933analysis}, and random orthogonal projection \cite{johnson1984extensions} on the two-dimensional stochastic NS benchmark using a frozen pretrained FNO. Here, the FNO is separately pretrained on eight-step windows with full noise input and serves as a common reconstruction operator for all observation strategies. As shown in \Cref{fig:fno-observation-efficiency}, TANCO achieves comparable accuracy to temporal DCT at the smallest budget and outperforms all competing observation strategies at larger budgets. With only 512 coefficients (25\% of the full noise dimension), TANCO achieves lower reconstruction error than temporal DCT using twice the budget. At 1,024 coefficients, its mean trajectory error differs from that of the full-noise FNO by only 0.19\%.

These results reveal that the statistical importance of noise components does not necessarily coincide with their importance to the solution dynamics. By exploiting the sensitivity of the learned evolution operator, TANCO identifies a compact representation of the stochastic forcing that preserves the information relevant to trajectory reconstruction, recovering nearly the full-noise accuracy with only half of the original noise dimension.

\begin{figure}[htbp]
    \centering
    \includegraphics[width=\textwidth]{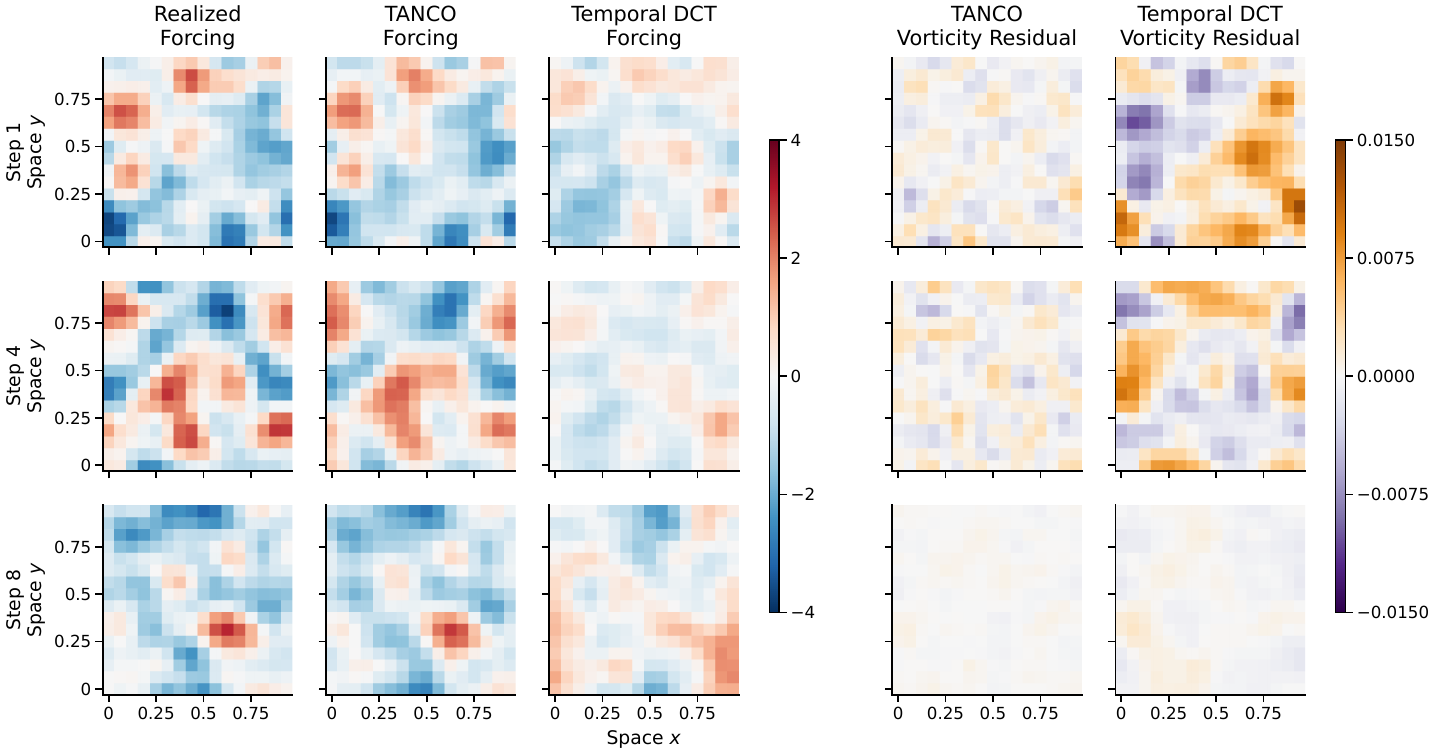}
    \vspace{-0.2in} 
    \caption{Reconstructed forcing fields and induced vorticity differences for temporal DCT and TANCO at steps 1, 4, and 8 of a test window, with 512 observation coefficients per window.}
    \label{fig:noise-features}
\end{figure}

To illustrate the effect of different noise representations, \Cref{fig:noise-features} compares DCT and TANCO within a representative eight-step test window at an observation budget of 512 coefficients. TANCO better preserves the spatiotemporal structure of the realized forcing and induces smaller vorticity distortions, particularly at intermediate time steps.

\subsubsection{Cross-Operator Transfer}
After having established the observation efficiency of TANCO using a fixed FNO, we now examine whether its noise representation retains its advantages across different neural operator architectures. We focus on FNO, which shares a spectral representation with TANCO, and DLR-Net and NORS, which are the second-best methods in several benchmarks in Experiment I. The same TANCO observation basis is transferred to each receiving operator and compared with temporal DCT at observation budgets of 512 and 1,024 coefficients per window.

As shown in \Cref{tab:cross_operator_transfer}, all three operators achieve lower trajectory reconstruction errors with TANCO observations at both budgets. The improvements are particularly pronounced at the smaller budget, where the errors of FNO, NORS, and DLR-Net are reduced by 28.8\%, 31.3\%, and 5.1\%, respectively. These improvements are consistent across all three random seeds. The results demonstrate that the benefits of dynamics-informed noise observations extend beyond TANCO's native reconstruction architecture, providing a transferable representation of stochastic forcing for existing neural operators.

\begin{table}[htbp]
\centering
\caption{Cross-operator transfer on the two-dimensional stochastic NS benchmark. Relative $L^2$ trajectory errors are reported as mean $\pm$ std. Budgets count real-valued coefficients per window, and reductions are relative to temporal DCT.}
\label{tab:cross_operator_transfer}
\small
\setlength{\tabcolsep}{3pt}
\newcommand{\reduction}[1]{\textcolor[HTML]{237A57}{$\boldsymbol{\downarrow}$}\,#1\%}
\begin{tabular*}{\linewidth}{@{\extracolsep{\fill}}lccc@{\hspace{12pt}}ccc@{}}
\toprule
& \multicolumn{3}{c@{\hspace{12pt}}}{512 coefficients (25\%)}
& \multicolumn{3}{c@{}}{1,024 coefficients (50\%)} \\
\cmidrule(lr){2-4}
\cmidrule(lr){5-7}
Method
& \shortstack{DCT} & TANCO & Reduction
& \shortstack{DCT} & TANCO & Reduction \\
\midrule

FNO
& \err{4.86e-02}{4.32e-03}
& \besterr{3.46e-02}{3.42e-03}
& \reduction{28.8}
& \err{3.78e-02}{3.58e-03}
& \besterr{3.11e-02}{2.55e-03}
& \reduction{17.9} \\
\addlinespace[7pt]

NORS
& \err{4.17e-02}{4.60e-04}
& \besterr{2.86e-02}{1.02e-03}
& \reduction{31.3}
& \err{3.14e-02}{8.70e-04}
& \besterr{2.61e-02}{1.14e-03}
& \reduction{16.8} \\
\addlinespace[7pt]

DLR-Net
& \err{1.28e-01}{1.60e-02}
& \besterr{1.22e-01}{1.53e-02}
& \reduction{5.1}
& \err{1.27e-01}{1.35e-02}
& \besterr{1.22e-01}{1.12e-02}
& \reduction{3.9} \\

\bottomrule
\end{tabular*}
\end{table}

\subsection{Experiment III: Sensitivity Geometry Recovery}
Having established the effectiveness and transferability of dynamics-informed noise observations, we now investigate how faithfully the learned evolution operator captures the noise sensitivity geometry of the reference discrete dynamics.

The effectiveness of TANCO relies on the ability of the learned evolution operator to capture the sensitivity of the solution trajectory to stochastic forcing. To assess this ability, we compare the Gram matrices $G_{\mathrm{learn}}$ and $G_{\mathrm{ref}}$ constructed from the learned and reference discrete dynamics, respectively. We quantify their agreement using the relative Frobenius discrepancy and the principal angles between their leading eigenspaces \cite{holodnak2018probabilistic}:
\begin{equation} \varepsilon_G= \frac{\|G_{\mathrm{learn}}-G_{\mathrm{ref}}\|_F} {\|G_{\mathrm{ref}}\|_F}, \quad \theta_i=\arccos\sigma_i \bigl(U_{\mathrm{learn}}^\top U_{\mathrm{ref}}\bigr), \end{equation}
where $U_{\mathrm{learn}}$ and $U_{\mathrm{ref}}$ contain the leading $m$ orthonormal eigenvectors of the respective Gram matrices, and $\sigma_i$ denotes the $i$-th singular value. These metrics assess whether the learned dynamics preserve both the distribution of noise sensitivity and the dominant noise directions identified by the reference dynamics.

\Cref{tab:gram_agreement} reports the agreement between the learned and reference Gram matrices across all six benchmark configurations. For a consistent comparison, the principal angles are evaluated at a fixed subspace dimension of $m=132$. The relative Gram discrepancy remains below $6\times10^{-3}$ across all benchmarks and below $10^{-6}$ for all one-dimensional problems. Moreover, even for the two-dimensional NS equation, which exhibits the largest discrepancy, the maximum principal angle remains below $0.1^\circ$. These results demonstrate that the learned evolution operator faithfully captures the noise sensitivity geometry of the reference discrete dynamics, preserving both the overall Gram structure and the dominant observation subspaces. This close agreement provides a numerical justification for constructing dynamics-informed noise observations from learned dynamics rather than directly accessing the reference solver.

\begin{table}[htbp]
\centering
\caption{Agreement between the learned and reference Gram matrices across six SPDE benchmark configurations. Principal angles are evaluated at a fixed subspace dimension of $m=132$.}
\label{tab:gram_agreement}
\begin{tabular}{lccc}
\toprule
Benchmark
& Gram discrepancy
& Mean angle ($^\circ$)
& Max angle ($^\circ$)  \\
\midrule
KdV ($Q$-Wiener)
& 6.93e-08 & 1.48e-05 & 1.85e-04 \\

KdV (Cylindrical)
& 2.05e-07 & 1.12e-05 & 1.11e-04 \\

2D NS
& 5.65e-03 & 3.19e-02 & 9.08e-02 \\

$\Phi^4_1$ ($\sigma=0.1$)
& 4.14e-09 & 9.13e-09 & 1.91e-06 \\

$\Phi^4_1$ ($\sigma=1$)
& 1.18e-09 & 6.66e-08 & 6.50e-06 \\

KPZ
& 4.25e-10 & 1.56e-10 & 2.69e-09 \\
\bottomrule
\end{tabular}
\end{table}

\subsection{Experiment IV: Validation of the Linearized Compression Risk}
To test the first-order approximation of compression risk \cite{zahm2020gradient}, we run the same learned evolution with the full and projected noise. Let $F_{\theta,u_0}(\eta)$ denote the window trajectory obtained from $u_0$ by supplying the step drives $E_jL\eta$ to \Cref{eq:complete_state_evolution_rule}. Thus $F_{\theta,u_0}(P\boldsymbol{\xi})=\mathcal G_\theta(u_0,U^\top\boldsymbol{\xi})$ for $P=UU^\top$. For each realization, we compare the trajectory difference with its linearization at the full input, corresponding to $a=\boldsymbol{\xi}$ in \Cref{lem:nonlinear}. The two mean squared errors are
\begin{equation}
\begin{aligned}
\mathcal{R}_{\mathrm{lin}}(P) &=\mathbb{E}\left[\|DF_{\theta,u_0}(\boldsymbol{\xi})(I-P)\boldsymbol{\xi}\|_W^2\right],\\
\mathcal{R}_{\mathrm{nl}}(P) &=\mathbb{E}\left[\|F_{\theta,u_0}(\boldsymbol{\xi})-F_{\theta,u_0}(P\boldsymbol{\xi})\|_W^2\right],
\end{aligned}
\end{equation}
where both risks are evaluated using the same initial states, noise realizations, and evolution operator over eight-step windows.

\begin{figure}[htbp]
    \centering
    \includegraphics[width=\textwidth]{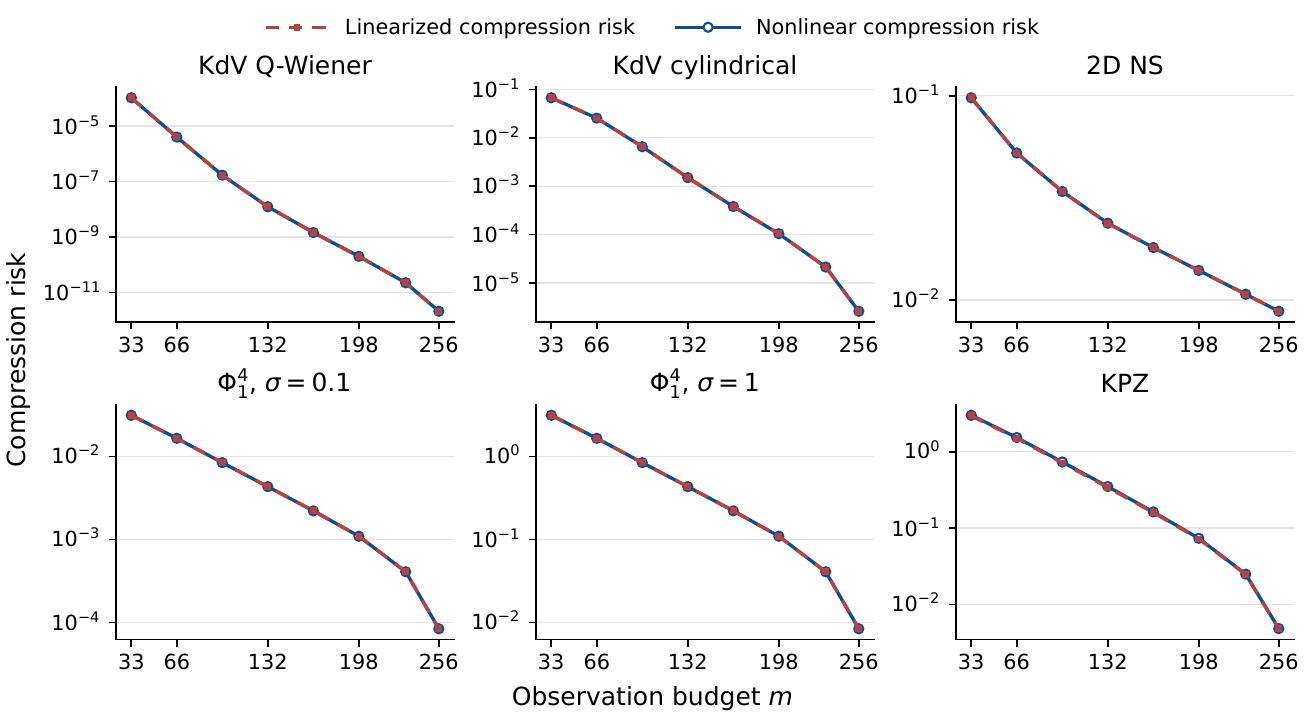}
    \vspace{-0.2in} 
    \caption{Comparison of linearized and nonlinear compression risks under varying observation budgets across six SPDE benchmark configurations.}
    \vspace{-0.2in} 
    \label{fig:window-risk}
\end{figure}

As shown in \Cref{fig:window-risk}, the linearized and nonlinear compression risks exhibit nearly identical decay profiles across all six benchmark configurations and observation budgets ranging from 33 to 256. This agreement persists over several orders of magnitude, despite substantial differences in the underlying dynamics and noise intensities. In particular, the close agreement observed for the strongly forced $\Phi^4_1$ model and the singular KPZ equation demonstrates the effectiveness of the first-order approximation even in these nonlinear stochastic systems. These results provide numerical evidence that the linearized risk underlying the Gram-based observation design reliably characterizes nonlinear compression errors within the considered evolution windows.

\section{Discussions and Conclusions} \label{sec:conclusion}
In this work, we have investigated the reconstruction of stochastic solution trajectories under limited noise observations, shifting the focus from solution operator approximation alone to the identification of dynamically relevant stochastic information. To this end, we developed TANCO, which integrates tangent-aware noise compression with structure-informed operator learning. Our theoretical analysis establishes the optimality of the observation design with respect to the linearized reconstruction risk and quantifies the near-optimality of observations derived from learned dynamics. We further characterize the fundamental reconstruction limits in the Gaussian small-noise regime and establish end-to-end reconstruction error bounds. Together, these results provide a mathematical foundation for exploiting learned evolution dynamics to guide goal-oriented noise observation.

The numerical results complement our theoretical findings by demonstrating the effectiveness of dynamics-informed noise observations across diverse stochastic dynamics. Despite receiving only a reduced representation of the stochastic forcing, TANCO consistently achieves lower trajectory reconstruction errors than the full-noise operator learning baselines. More importantly, the improvements in observation efficiency and cross-operator transferability indicate that the benefits of the proposed noise representation extend beyond a particular reconstruction architecture. The accurate recovery of noise sensitivity geometry and the close agreement between linearized and nonlinear compression risks further support the use of learned dynamics for observation design. These findings suggest that improving the quality of stochastic information offers a promising route toward accurate and efficient stochastic operator learning.

The goal-oriented perspective developed in this work opens several avenues for further research. In particular, extending dynamics-informed observation design to more general stochastic driving processes and developing adaptive observation mechanisms may further broaden the applicability of TANCO. Beyond SPDEs, the underlying principle of exploiting learned dynamics to identify informative input directions may also benefit other scientific computing problems involving high-dimensional inputs and limited information budgets. Broadly, this work highlights the potential of scientific machine learning to move beyond solution approximation toward the principled design of information acquisition for complex dynamical systems.

\section*{Data Availability}
The datasets we used in this study are publicly available through SPDEBench \cite{zhu2025spdebench} at \url{https://huggingface.co/SSPDEBench/datasets}, and the code is available from the corresponding author on request.

\section*{Declaration of AI Use}
During the preparation of this manuscript, the authors used generative AI tools to assist with academic writing, language refinement, mathematical discussions, and code development. All AI-assisted content was carefully reviewed and verified by the authors. The authors assume responsibility for all content.
\vspace{-0.1in} 
\section*{Conflict of interest}
The authors declared that they have no conflict of interest.

\appendix
\crefalias{section}{appendix}
\input{TANCO_appendix}

\bibliographystyle{siamplain}
\bibliography{TANCO_references}

\end{document}

%% file: TANCO_shared.tex
\usepackage{booktabs}
\usepackage{graphicx}
\usepackage{amsmath}

\newcommand{\err}[2]{%
    \ensuremath{\vcenter{\hbox{\shortstack{#1\\[2pt]\textpm\,#2}}}}}
\newcommand{\besterr}[2]{%
    \err{\textbf{#1}}{#2}}
\newcommand{\secondbesterr}[2]{%
    \err{\underline{#1}}{#2}}
\usepackage{lipsum}
\usepackage{amsfonts}
\usepackage{epstopdf}
\usepackage{algorithmic}
\ifpdf
  \DeclareGraphicsExtensions{.eps,.pdf,.png,.jpg}
\else
  \DeclareGraphicsExtensions{.eps}
\fi

\usepackage{enumitem}
\setlist[enumerate]{leftmargin=.5in}
\setlist[itemize]{leftmargin=.5in}

\newsiamremark{remark}{Remark}
\newsiamremark{hypothesis}{Hypothesis}
\crefname{hypothesis}{Hypothesis}{Hypotheses}
\newsiamthm{claim}{Claim}
\newsiamremark{fact}{Fact}
\crefname{fact}{Fact}{Facts}

\headers{TANCO for SPDEs}{B. Hu and Z. Li}

\newcommand{\papertitle}{Learning Dynamics to Observe Noise: Goal-Oriented Reconstruction of Stochastic PDEs}
\title{\papertitle\thanks{A preprint.
\funding{This work was supported by the National Natural Science Foundation of China (12671434, 12571391, 12271366).}}}

\author{Bingcheng Hu\thanks{Department of Mathematics, Shanghai Normal University, Shanghai, China.}
  \and Zhaoxiang Li\thanks{Corresponding author. Department of Mathematics, Shanghai Normal University, Shanghai, China. (\email{zxli@shnu.edu.cn}) }}

\ifpdf
  \hypersetup{
    pdftitle={\papertitle},
    pdfauthor={Bingcheng Hu and Zhaoxiang Li}
  }
\fi

\usepackage{amsopn}


%% file: TANCO_appendix.tex
\section{Benchmark Discretizations}\label{app:discretization}
The configurations in \Cref{tab:main_results} use the spatial grids and time updates described below. The step count in each case refers to the full trajectory rollout.

\paragraph{\textbf{KdV}}
We use a one-dimensional FFT on 256 equally spaced points in $[0,1)$ with $\Delta x=1/256$. The learned map advances the state by one saved time interval of $\Delta t=0.001$ and is applied for 50 steps.

\paragraph{\textbf{NS}}
On the $16\times16$ grid of the unit periodic square, we use a two-dimensional FFT and Fourier multipliers to recover the velocity and compute the vorticity gradient. We evaluate their advection product $\boldsymbol{u}\cdot\nabla\omega$ on the physical grid. We train a one-step map at $\Delta t=0.01$, fine-tune it in closed loop, and roll it out for 100 steps.

\paragraph{\textbf{$\Phi^4_1$}}
Both noise levels use a discrete sine transform on a grid of 129 points in $[0,1]$ with $\Delta x=1/128$. We evaluate reconstruction errors on the first 128 points. The learned one-step map uses $\Delta t=0.001$ and is applied for 50 steps.

\paragraph{\textbf{KPZ}}
On the 129-point grid in $[0,1]$ with $\Delta x=1/128$, we approximate the gradient by centered differences and the diffusion operator by a tridiagonal second-difference matrix. Each update treats diffusion implicitly and evaluates the squared gradient explicitly at the current state. The rollout uses 50 steps of $\Delta t=0.001$.

\section{Model Parameter Counts} \label{app:model_parameter_counts}
\Cref{tab:model_parameter_counts} reports the total number of parameters for each method in the six configurations of \Cref{tab:main_results}. TANCO has about 0.039M parameters in each KdV configuration and 0.059M in 2D NS. The counts for $\Phi^4_1$ are about 0.377M at $\sigma=0.1$ and 0.144M at $\sigma=1$, and the KPZ model has about 0.156M. TANCO has the lowest parameter count in five of the six configurations.

\begin{table}[htbp]
\centering
\caption{Total model parameter counts for the six configurations in \Cref{tab:main_results}. The lowest parameter count in each configuration is highlighted in \textbf{bold}, and the second lowest ones are \underline{underlined}.}
\label{tab:model_parameter_counts}
\small
\setlength{\tabcolsep}{3pt}
\begin{tabular*}{\linewidth}{@{\extracolsep{\fill}}lcccccc@{}}
\toprule
& \multicolumn{2}{c}{KdV} & \multicolumn{1}{c}{NS} & \multicolumn{2}{c}{$\Phi^4_1$} & \multicolumn{1}{c}{KPZ} \\
\cmidrule(lr){2-3}
\cmidrule(lr){4-4}
\cmidrule(lr){5-6}
\cmidrule(lr){7-7}
Method & \shortstack{$Q$-Wiener} & \shortstack{Cylindrical} & \shortstack{$Q$-Wiener} & $\sigma=0.1$ & $\sigma=1$ & \shortstack{$\sigma=1, \lambda=0.5$} \\
\midrule
FNO & 1.056M & 1.646M & 12.59M & 9.840M & 3.284M & 9.840M \\
DLR-Net & 0.264M & 0.264M & 1.052M & 0.264M & 0.264M & 0.264M \\
GT & \underline{0.204M} & \underline{0.204M} & \underline{0.404M} & \textbf{0.204M} & \underline{0.204M} & \underline{0.204M} \\
NSPDE & 2.104M & 2.104M & 8.395M & 6.560M & 6.560M & 6.560M \\
DeepONet & 1.738M & 1.738M & 3.376M & 4.395M & 0.919M & 0.909M \\
NORS & 1.052M & 1.052M & 4.198M & 1.052M & 1.052M & 4.203M \\
\midrule
TANCO  & \textbf{0.039M} & \textbf{0.039M} & \textbf{0.059M} & 0.377M & \textbf{0.144M} & \textbf{0.156M} \\
\bottomrule
\end{tabular*}
\end{table}

\section{Dataset Splits} \label{app:dataset}
Following the data partitioning protocol of SPDEBench \cite{zhu2025spdebench}, we split the 1,200 trajectories in each benchmark configuration into training, validation, and test sets of 840, 180, and 180 trajectories, respectively (70\%/ 15\%/ 15\%). The partition is determined by a fixed random permutation of trajectory indices. Data partitioning is performed at the trajectory level prior to temporal window extraction, ensuring that all windows from the same trajectory remain within a single split. TANCO and all baselines share identical data partitions. Model fitting and data-dependent observation basis construction are performed exclusively on the training set, while the validation set is used for checkpoint and hyperparameter selection. All three runs in the main comparison use random seeds 100, 200, and 300 with the data partition held fixed. For each run, the test error is obtained by averaging the relative $L^2$ trajectory errors over the 180 test trajectories.

\section{Observation Budgets} \label{app:observation_budgets}
\Cref{tab:observation_budgets} reports counts per window of eight saved time steps for the configurations in \Cref{tab:main_results}. The grid ratio divides the number of scalar noise values on the baseline input grid by the number of real coefficients TANCO transmits. For $\Phi^4_1$, the grid count uses 128 spatial points and excludes the duplicate periodic endpoint in TANCO's internal representation. In each KdV configuration, the 2,048 grid values represent 264 effective real noise degrees of freedom, so sending 132 coefficients halves the effective noise dimension.

\begin{table}[htbp]
\centering
\caption{Noise grid values and transmitted coefficients per eight-step window.}
\label{tab:observation_budgets}
\small
\begin{tabular}{lrrr}
\toprule
Configuration & Grid values & Coefficients & Grid ratio \\
\midrule
KdV ($Q$-Wiener) & 2,048 & 132 & $15.52\times$ \\
KdV (cylindrical) & 2,048 & 132 & $15.52\times$ \\
2D NS ($Q$-Wiener) & 2,048 & 1,024 & $2.00\times$ \\
$\Phi^4_1$ ($\sigma=0.1$) & 1,024 & 192 & $5.33\times$ \\
$\Phi^4_1$ ($\sigma=1$) & 1,024 & 232 & $4.41\times$ \\
KPZ ($\sigma=1$, $\lambda=0.5$) & 1,032 & 256 & $4.03\times$ \\
\bottomrule
\end{tabular}
\end{table}

\section{Ablation Study} \label{app:ablation}
We conduct an ablation study on the two-dimensional stochastic NS benchmark with a fixed observation budget of 512 real-valued coefficients per eight-step window. We individually replace Gram-based observations with anchored temporal DCT, remove the neural residual branch, and remove the endpoint anchoring constraint, while keeping the spectral decoding backbone and evaluation protocol unchanged.

As shown in \Cref{tab:ablation}, the three variants increase the trajectory reconstruction error by 55.7\%, 26.2\%, and 7.2\%, respectively. Dynamics-informed observations provide the largest contribution to reconstruction accuracy, while the lightweight residual CNN with 737 trainable parameters further improves performance. Endpoint anchoring reduces both trajectory and terminal-state errors, demonstrating its contribution to autoregressive reconstruction.

\begin{table}[htbp]
\centering
\caption{Ablation study of TANCO on the two-dimensional stochastic NS benchmark with a fixed observation budget of 512 real-valued coefficients per window. Relative errors are reported as mean $\pm$ standard deviation. The last column denotes the relative increase in trajectory error compared with the full model.}
\label{tab:ablation}
\newcommand{\errorincrease}[1]{\textcolor[HTML]{B73333}{$\boldsymbol{\uparrow}$}\,#1\%}
\begin{tabular}{lccc}
\toprule
Model variant
& \shortstack{Trajectory\\Rel.$L^2$}
& \shortstack{Terminal\\Rel.$L^2$}
& \shortstack{Error\\increase} \\
\midrule

w/o Dynamics-informed Observation
& \err{3.95e-02}{3.82e-05}
& \err{3.31e-02}{7.76e-05}
& \errorincrease{55.7} \\
\addlinespace

w/o Neural Residual
& \err{3.20e-02}{2.30e-06}
& \err{3.91e-02}{3.62e-06}
& \errorincrease{26.2} \\
\addlinespace

w/o Endpoint Anchor
& \err{2.72e-02}{3.42e-05}
& \err{3.07e-02}{1.09e-04}
& \errorincrease{7.2} \\

\midrule

TANCO (Full)
& \besterr{2.54e-02}{3.59e-05}
& \besterr{2.77e-02}{1.05e-04}
& -- \\

\bottomrule
\end{tabular}
\end{table}